\documentclass[11pt,a4paper]{article}
\usepackage[utf8]{inputenc}
\usepackage{amsmath,amssymb,amsthm,mathrsfs}
\usepackage[margin=1.05in]{geometry}
\usepackage{pgfplots}
 \pgfplotsset{compat=1.17}
 \usetikzlibrary{patterns}
\usepackage{float}
\usepgfplotslibrary{fillbetween}
\usepackage{hyperref}
\usepackage[protrusion=true,expansion=false]{microtype}
\usepackage{enumerate}
\numberwithin{equation}{section}

\newtheorem{theorem}{Theorem}[section]
\newtheorem{proposition}[theorem]{Proposition}
\newtheorem{lemma}[theorem]{Lemma}
\newtheorem{corollary}[theorem]{Corollary}
\theoremstyle{remark}
\newtheorem{remark}[theorem]{Remark}
\usepackage{xcolor}
\newcommand{\BN}{\mathbb{B}^N}
\newcommand{\RN}{\mathbb{R}^N}
\newcommand{\R}{\mathbb{R}}
\newcommand{\La}{\Lambda}
\newcommand{\dV}{\,dV_{\BN}}
\newcommand{\normL}[1]{\|#1\|_{\La}}
\newcommand{\normlam}[2]{\|#1\|_{#2}}
\newcommand{\Et}{\widetilde{E}}
\newcommand{\mt}{\widetilde{m}}
\newcommand{\Ad}{\mathcal{A}_p}

\begin{document}

\title{Positive normalized solutions of the nonlinear Schr\"odinger equation on the hyperbolic space via the mass map}
\date{}
   \author{ { \bf Divya Goel$\,$\footnote{e-mail: {\tt divya.mat@iitbhu.ac.in}} } \\ Department of Mathematical Sciences, Indian Institute of Technology (BHU),\\ Varanasi 221005, India\\ { \bf Diksha Gupta$\,$\footnote{e-mail: {\tt dikshagupta1232@gmail.com}} } \\ Instituto de Matem\'aticas, Universidad Nacional Aut\'onoma de M\'exico,\\ Circuito Exterior, Ciudad Universitaria, 04510 Ciudad de M\'exico, Mexico}

\maketitle

\begin{abstract}
We study positive solutions with prescribed $L^2$-norm of $-\Delta_{\mathbb{B}^N}u=\mu u+|u|^{p-2}u$ on the hyperbolic space $\mathbb{B}^N$, $N\ge3$, $2<p<2^*$. By a theorem of Mancini and Sandeep, every positive solution lies, up to an isometry, on one branch $(U_\lambda)_{\lambda<(N-1)^2/4}$, so the admissible masses are determined by the mass map $M(\lambda)=\|U_\lambda\|_{L^2(\mathbb{B}^N)}^2$. We prove that $M$ is of class $C^1$ and determine its behavior at both ends of the branch. For $p<2+\frac4N$, the admissible masses form a half-line $[a_*,\infty)$ with $a_*>0$, and for $p>2+\frac4N$ every mass is admissible. For $p<2+\frac4N$, we also find the masses for which the energy has a global minimizer on the $L^2$-sphere, and for large masses, we prove that this minimizer is unique up to symmetries and give the asymptotics of its energy. For $p=2+\frac4N$ and $N=3$, there is no ground state, and the admissible masses are exactly those larger than the mass of the Euclidean ground state, while for $N\ge4$ the existence of ground states is reduced to a sharp Poincar\'e--Gagliardo--Nirenberg inequality.
\end{abstract}
\section{Introduction}

We study the pairs $(u,\mu)\in H^1(\BN)\times\R$ that solve
\begin{equation}\label{eq:P}
-\Delta_{\BN}u=\mu u+|u|^{p-2}u\quad\text{in }\BN
\end{equation}
and satisfy the mass constraint
\begin{equation}\label{eq:mass}
\int_{\BN}|u|^2\dV=a^2 .
\end{equation}
Here $\BN$, forn $N\ge 3$ is the hyperbolic space of constant sectional curvature $-1$, realized as the Poincar\'e ball model, $\Delta_{\BN}$ is the Laplace--Beltrami operator, $a>0$ is prescribed, and
\begin{equation}\label{eq:prange}
2<p<2^*:=\frac{2N}{N-2}.
\end{equation}
The parameter $\mu\in\R$ is not prescribed but appears as a Lagrange multiplier. Such solutions are commonly referred to as \emph{normalized solutions}. If $u$ solves \eqref{eq:P}, then $\psi(t,x)=e^{-i\mu t}u(x)$ is a standing wave of the nonlinear Schr\"odinger equation
\[
i\,\partial_t\psi+\Delta_{\BN}\psi+|\psi|^{p-2}\psi=0,
\]
whose flow conserves the $L^2$-norm and the energy, see \cite{Caz,BD} for the dynamical background. Throughout, the \emph{mass} of $u$ is $a=\|u\|_{L^2(\BN)}$. Solutions of \eqref{eq:P}--\eqref{eq:mass} are critical points of the energy
\begin{equation*}
E(u)=\frac12\int_{\BN}|\nabla_{\BN}u|^2\dV-\frac1p\int_{\BN}|u|^p\dV
\end{equation*}
restricted to the sphere
\begin{equation}\label{eq:S}
S(a)=\Big\{u\in H^1(\BN):\ \|u\|_{L^2(\BN)}^2=a^2\Big\},
\qquad
m(a):=\inf_{S(a)}E\ \in[-\infty,\infty).
\end{equation}

A \emph{ground state} of mass $a$ is a global minimizer of $E$ on $S(a)$. The function $Q$ introduced below keeps its customary name of Euclidean ground state.

The exponent $\bar p:=2+\frac4N$ is called \emph{mass-critical}. On $\RN$, the picture is classical. For $2<p<\bar p$, global minimizers exist for every mass \cite{L1,L2}. For $\bar p<p<2^*$, normalized solutions exist for every mass \cite{J}. At $p=\bar p$, the $L^2$-preserving dilations $u_t(x)=t^{N/2}u(tx)$ satisfy $E(u_t)=t^2E(u)$, and the sharp Gagliardo--Nirenberg inequality of Weinstein \cite{W} gives, for the Euclidean infimum $m_{\RN}(a)$,
\[
m_{\RN}(a)=0\ \text{ for }a\le\|Q\|_{L^2(\RN)},\qquad
m_{\RN}(a)=-\infty\ \text{ for }a>\|Q\|_{L^2(\RN)},
\]
and positive solutions exist only for the mass $\|Q\|_{L^2(\RN)}$. Here $Q$ is the unique positive radial solution of $-\Delta Q+Q=Q^{p-1}$ on $\RN$ \cite{Kw}. For bounded domains, where this rigidity is broken by the boundary, see \cite{NTV14,NTV}.

On the hyperbolic space, the unconstrained problem
\begin{equation}\label{eq:uncon}
-\Delta_{\BN}u=\lambda u+u^{p-1},\qquad u>0,
\end{equation}
was settled by Mancini and Sandeep \cite{MS}. The bottom of the $L^2$-spectrum of $-\Delta_{\BN}$ is $\La:=\tfrac{(N-1)^2}{4}>0$. By \cite[Theorems 1.1, 1.3, 1.4]{MS} (see also \cite{BS}), for every $\lambda<\La$ there is a positive solution in $H^1(\BN)$ of \eqref{eq:uncon}, and it is radially symmetric-decreasing about a point and unique up to hyperbolic isometries. We denote by $U_\lambda$ the solution that is radially symmetric-decreasing about the origin, and we call $\{U_\lambda\}_{\lambda<\La}$ the \emph{branch} of positive solutions. For $\lambda\ge\La$ there is no positive solution in $H^1(\BN)$.

Christianson and Marzuola \cite{CM} also constructed positive solutions of \eqref{eq:uncon} for every $\lambda<\La$. For $2<p<\bar p$, they minimize the functional $\mathcal E_1$ of \cite[Section~5]{CM}, which is obtained from $E$ by the conjugation of \cite[Section~4]{CM} and does not contain the constant $\La$. They prove that the set of minimizers is orbitally stable whenever the infimum of $\mathcal E_1$ on the sphere is negative \cite[Proposition~6.3]{CM}, in particular for large masses. See \cite{CMMT} for weakly homogeneous spaces and \cite{BD,BDLM} for the dynamics. Mukherjee \cite{Mu} proved that the best constant in the Gagliardo--Nirenberg inequality on $\BN$ is the Euclidean one and is not attained, as conjectured in \cite{CMMT}. For a mass-subcritical nonlinearity, Alves and Shen \cite[Theorem~4.1]{AS} obtained global minimizers on $S(a)$ with a negative multiplier, for every $a$ larger than some $a_{\mathrm{AS}}$. For $p\ge\bar p$, their results require a dominant mass-subcritical term, so the pure power is not covered, and no $L^2$-invariant dilation is available on $\BN$ \cite[Remark~2]{AS}. These results concern large masses. They do not determine which masses are admissible.

\smallskip
\textbf{Main results and strategy of the proofs.} We treat the full range \eqref{eq:prange} through one function, the \emph{mass map}
\begin{equation*}
M(\lambda):=\|U_\lambda\|_{L^2(\BN)}^2,\qquad \lambda\in(-\infty,\La).
\end{equation*}
By the nonexistence and uniqueness theorems of \cite{MS}, every positive solution of \eqref{eq:P}--\eqref{eq:mass} lies on the branch, up to isometries. So the set of admissible masses
\begin{equation*}
\Ad:=\big\{a>0:\ \text{\eqref{eq:P}--\eqref{eq:mass} admits a positive solution } u\in H^1(\BN)\ \text{for some }\mu\in\R\big\}
\end{equation*}
is the range of $M^{1/2}$, and the analysis of $M$ replaces the missing dilation. Following the mass along a branch of solutions of the unconstrained problem is the global branch approach of \cite{BZZ,JZZ,HS1,HS2}. For bounded domains, see \cite{NTV14,PV,SZ,LiangSong2024,Soave2026}. Theorems~\ref{thm:branch} and~\ref{thm:masses} below are the counterpart on $\BN$, for the pure power, of the results of \cite{JZZ} on $\RN$. Here neither end of the branch can be treated by scaling, and the continuity of $M$ comes from compactness along the branch and the uniqueness theorem of \cite{MS}. 

Throughout, $Q$ denotes the Euclidean ground state of Lemma~\ref{lem:Q} below, and $\alpha:=\frac{1}{p-2}$, so that $\frac N2-2\alpha$ is negative, zero, or positive according to whether $p<\bar p$, $p=\bar p$, or $p>\bar p$.
Our first result describes the mass map.
\begin{theorem}\label{thm:branch}
Let $N\ge3$ and $2<p<2^*$. Set $P(\lambda):=\|U_\lambda\|_{L^p(\BN)}^p$.
\begin{enumerate}[(i)]
\item Every positive solution $u\in H^1(\BN)$ of \eqref{eq:P} has a multiplier $\mu<\La$ and equals $U_\mu$ up to a hyperbolic isometry. Consequently, $\Ad=\{M(\lambda)^{1/2}:\lambda<\La\}$.
\item For $\omega>0$, write $\lambda=-\omega$. As $\omega\to+\infty$,
\[
\omega^{\frac N2-2\alpha}\,M(-\omega)\longrightarrow\|Q\|_{L^2(\RN)}^2,
\qquad
\omega^{\frac N2-p\alpha}\,P(-\omega)\longrightarrow\|Q\|_{L^p(\RN)}^p .
\]
In particular, as $\lambda\to-\infty$, $M(\lambda)$ tends to $+\infty$, $\|Q\|_{L^2(\RN)}^2$, or $0$, according to whether $p<\bar p$, $p=\bar p$, or $p>\bar p$.
\item $M$ and $P$ are continuous on $(-\infty,\La)$.
\item $M(\lambda)\to+\infty$ as $\lambda\to\La^-$.
\item $M$ and $P$ are of class $C^1$ on $(-\infty,\La)$, and $P'=-\frac{p}{p-2}M$. As $\omega\to+\infty$,
\[
M'(-\omega)=\omega^{2\alpha-\frac N2-1}\Big(\Big(\frac N2-2\alpha\Big)\|Q\|_{L^2(\RN)}^2+o(1)\Big).
\]
Consequently, if $p\neq\bar p$, there is $\lambda_*<\La$ such that $M$ is strictly decreasing on $(-\infty,\lambda_*]$ when $p<\bar p$, and strictly increasing on $(-\infty,\lambda_*]$ when $p>\bar p$.
\end{enumerate}
\end{theorem}
Items (i)--(iv) rest on \cite{MS}. The $C^1$-regularity of $P$ and the identity $P'=-\frac p{p-2}M$ (Proposition~\ref{prop:action}) use only (iii), and that $M$ is integrable near $\La$, although it blows up there. The $C^1$-regularity of $M$ and the asymptotics of $M'$ are proved in Section~\ref{sec:mono} using the nondegeneracy theorem of Ganguly and Sandeep \cite{GaS}. At $p=\bar p$, they give only $M'(-\omega)=o(\omega^{-1})$, which has no definite sign. The sign of $M'$ enters the stability criteria of \cite{VK,SS,GSS}, but we do not study stability here. The intermediate value theorem then gives the set of admissible masses.
\begin{theorem}\label{thm:masses}
Let $N\ge3$ and $2<p<2^*$.
\begin{enumerate}[(i)]
\item If $2<p<\bar p$, then $M$ attains its minimum on $(-\infty,\La)$, and with $a_*=a_*(N,p):=\big(\min_{(-\infty,\La)}M\big)^{1/2}>0$,
\[
\Ad=[a_*,+\infty).
\]
In particular, there is no positive normalized solution of mass $a<a_*$, whereas on $\RN$ every mass is admissible. Moreover, let $\lambda_m$ be a minimum point of $M$. For every $a>a_*$, there exist $\lambda_1(a)<\lambda_m<\lambda_2(a)$ with $M(\lambda_1(a))=M(\lambda_2(a))=a^2$. The solutions $U_{\lambda_1(a)}$ and $U_{\lambda_2(a)}$ are not related by an isometry, and for any such choice, $\lambda_1(a)\to-\infty$ and $\lambda_2(a)\to\La$ as $a\to\infty$. Finally, with $\lambda_*$ as in Theorem~\ref{thm:branch}(v), for every $a>M(\lambda_*)^{1/2}$ there is, up to isometries, exactly one positive solution of \eqref{eq:P}--\eqref{eq:mass} with a multiplier $\mu\le\lambda_*$.

\item If $p=\bar p$, then
\[
\big(\|Q\|_{L^2(\RN)},+\infty\big)\subseteq\mathcal A_{\bar p},
\qquad
S_N^{N/4}\le\inf\mathcal A_{\bar p}\le\|Q\|_{L^2(\RN)},
\]
where $S_N$ is the best constant in the Poincar\'e--Sobolev inequality \eqref{eq:ps} for $q=2^*$. On $\RN$, by contrast, the only admissible mass is $\|Q\|_{L^2(\RN)}$. Moreover, let $(u_k,\mu_k)$ be positive solutions of \eqref{eq:P}--\eqref{eq:mass} with $a=a_k$. Then, as $k\to\infty$,
\[
a_k\to+\infty\ \Longleftrightarrow\ \mu_k\to\La,
\qquad
\mu_k\to-\infty\ \Longrightarrow\ a_k\to\|Q\|_{L^2(\RN)} .
\]
\item If $\bar p<p<2^*$, then
\[
\Ad=(0,+\infty),
\]
i.e., the problem admits a positive normalized solution for \emph{every} mass. Moreover, let $(u_k,\mu_k)$ be positive solutions of \eqref{eq:P}--\eqref{eq:mass} with $a=a_k$. Then, as $k\to\infty$,
\[
a_k\to0\ \Longleftrightarrow\ \mu_k\to-\infty,
\qquad
a_k\to+\infty\ \Longleftrightarrow\ \mu_k\to\La .
\]
Finally, there is $\underline a>0$ such that for every $0<a<\underline a$, the positive solution of \eqref{eq:P}--\eqref{eq:mass} is unique up to isometries.
\end{enumerate}
If $p\ge\bar p$, then $a_+:=\big(\sup_{\lambda\le0}M(\lambda)\big)^{1/2}$ is finite, and every positive normalized solution of mass $a>a_+$ has a \emph{positive} multiplier.
\end{theorem}

At $p=\bar p$, the converse implication $a_k\to\|Q\|_{L^2(\RN)}\Rightarrow\mu_k\to-\infty$ holds if and only if $\|Q\|_{L^2(\RN)}\notin\mathcal A_{\bar p}$, which is the case for $N=3$ (Theorem~\ref{thm:N3}). The multiplier lies in $(-\infty,\La)$, not necessarily in $(-\infty,0)$. By the Nehari identity, $E(U_\lambda)=\frac\lambda2M(\lambda)+\frac{p-2}{2p}P(\lambda)$, so a solution with $\mu\ge0$ has positive energy. For $p<\bar p$, the solutions of large mass with a multiplier close to $\La$ are therefore not ground states, because $m(a)<0$ for large $a$ (Corollary~\ref{cor:subcritmin}). For $p\ge\bar p$ there are no ground states of large mass at all, because $m(a)=-\infty$ for $a>\|Q\|_{L^2(\RN)}$ (Proposition~\ref{thm:B} and Theorem~\ref{thm:A}).

We now turn to $m(a)$. On $\BN$, the natural reference level is $\tfrac12\La a^2$, not $0$. Functions of mass $a$ that spread out have energy close to $\tfrac12\La a^2$, so $m(a)\le\tfrac12\La a^2$ for every $a$ and every $p$ (Proposition~\ref{prop:upper}). For $\bar p<p<2^*$, $m(a)=-\infty$ for every $a$ (Proposition~\ref{thm:B}). For $2<p<\bar p$, $E$ is coercive on $S(a)$, and $m(a)$ is attained if and only if $a\ge a_0$, where $a_0\ge a_*$ is given by the best constant of a Poincar\'e--Gagliardo--Nirenberg inequality (Corollary~\ref{cor:subcritmin}). For large $a$, the ground state is unique up to sign and isometries, and $m(a)$ is asymptotic to the energy of the Euclidean ground state of mass $a$ (Corollary~\ref{cor:large}). The mass-critical exponent is the delicate case.
\begin{theorem}\label{thm:A}
Let $N\ge3$ and $p=2+\tfrac4N$.
\begin{enumerate}[(i)]
\item With $S_N$ as in Theorem~\ref{thm:masses}(ii), set $a_1:=\max\big\{\big(\tfrac p2S_N\big)^{N/4},\ (N-2)^{-N/2}\|Q\|_{L^2(\RN)}\big\}$. Then $a_1\le\|Q\|_{L^2(\RN)}$, with equality for $N=3$. Moreover, $m(a)=\tfrac12\La a^2$ for every $0<a\le a_1$, and the infimum is not attained.
\item If $0<a\le\|Q\|_{L^2(\RN)}$, then
\[
\tfrac12\La a^2-\tfrac{(N-1)(N-3)}{24}\big(a/\|Q\|_{L^2(\RN)}\big)^{4/N}a^2\ \le\ m(a)\ \le\ \tfrac12\La a^2 .
\]
\item If $a>\|Q\|_{L^2(\RN)}$, then $m(a)=-\infty$.
\item Let $a_c:=\inf\big\{a>0:\ m(a)<\tfrac12\La a^2\big\}$. Then $a_1\le a_c\le\|Q\|_{L^2(\RN)}$, $m(a)=\tfrac12\La a^2$ for $0<a\le a_c$, $m(a)<\tfrac12\La a^2$ for $a>a_c$, and $m(a)$ is not attained for $0<a<a_c$. Moreover, $a_c=\|Q\|_{L^2(\RN)}$ if and only if
\begin{equation}\label{eq:PGN}
\|u\|_p^p\ \le\ \frac p2\,\|Q\|_{L^2(\RN)}^{-4/N}\,\|u\|_2^{4/N}\,\big(\|\nabla_{\BN}u\|_2^2-\La\|u\|_2^2\big)\qquad\text{for every }u\in H^1(\BN).
\end{equation}
If $a_c=\|Q\|_{L^2(\RN)}$, then $m(\|Q\|_{L^2(\RN)})$ is attained if and only if equality holds in \eqref{eq:PGN} for some $u\neq0$, and then it is attained by $U_\mu$, up to an isometry, with $M(\mu)=\|Q\|_{L^2(\RN)}^2$. If $a_c<\|Q\|_{L^2(\RN)}$, then for every $a\in[a_c,\|Q\|_{L^2(\RN)})$ the infimum $m(a)$ is attained by a positive solution of \eqref{eq:P}--\eqref{eq:mass}, which coincides with $U_{\mu_a}$ up to an isometry for some $\mu_a<\La$. This alternative does not occur for $N=3$.
\item As $\lambda\to-\infty$, $E(U_\lambda)-\tfrac12\La M(\lambda)\to\ell$, where $\ell>0$ is given in Proposition~\ref{prop:second}. In particular, for $\lambda$ sufficiently negative, $U_\lambda$ is not a ground state.
\end{enumerate}
\end{theorem}
Parts (i)--(iii) are proved in Section~\ref{sec:infimum}, part (iv) is Corollary~\ref{cor:dich}, and part (v) is Proposition~\ref{prop:second}. Inequality \eqref{eq:PGN} is the sharp Gagliardo--Nirenberg inequality \eqref{eq:gnsharp} of \cite{Mu} with $\|\nabla_{\BN}u\|_2^2$ replaced by the smaller quantity $\|\nabla_{\BN}u\|_2^2-\La\|u\|_2^2$, and with the same constant. It holds if $M(\lambda)\ge\|Q\|_{L^2(\RN)}^2$ for every $\lambda<\La$ (Corollary~\ref{cor:dich}). The equivalence between $a_c=\|Q\|_{L^2(\RN)}$ and \eqref{eq:PGN} follows from the definitions (Lemma~\ref{lem:Kp}(ii)), and it says nothing about whether \eqref{eq:PGN} holds. The analytic content of (iv) is the existence of minimizers when \eqref{eq:PGN} fails, which rests on the compactness results of Proposition~\ref{thm:C} and Lemma~\ref{lem:Kp}(iv). Whether \eqref{eq:PGN} holds for $N\ge4$ is open, and Section~\ref{sec:N3} reduces it to the sign of an explicit integral on a bounded piece of the branch. Other open questions are whether $m(\|Q\|_{L^2(\RN)})$ is attained for $N\ge4$, whether $a_0=a_*$ for $p<\bar p$, whether $\|Q\|_{L^2(\RN)}\in\mathcal A_{\bar p}$ for $N\ge4$, and whether $M$ is injective for $p\ge\bar p$. For $N=3$ the picture is complete.
 \begin{theorem}\label{thm:N3}
Let $N=3$ and $p=\bar p=\frac{10}{3}$, so that $\La=1$.
\begin{enumerate}[(i)]
\item For every $0<a\le\|Q\|_{L^2(\R^3)}$, $m(a)=\tfrac12\La a^2$ and the infimum is not attained. Together with Theorem~\ref{thm:A}(iii), this shows that there is no ground state of any mass $a>0$.
\item $M(\lambda)>\|Q\|_{L^2(\R^3)}^2$ for every $\lambda<\La$. Hence $\mathcal A_{\bar p}=\big(\|Q\|_{L^2(\R^3)},+\infty\big)$, and if $(u_k,\mu_k)$ are positive solutions of \eqref{eq:P}--\eqref{eq:mass} with $a=a_k$, then $a_k\to\|Q\|_{L^2(\R^3)}$ if and only if $\mu_k\to-\infty$.
\item $E(U_\lambda)>\tfrac12\La M(\lambda)$ for every $\lambda<\La$.
\end{enumerate}
In particular, $a_c=\|Q\|_{L^2(\R^3)}$ in Theorem~\ref{thm:A}(iv), and \eqref{eq:PGN} holds for $N=3$, with strict inequality for $u\neq0$.
\end{theorem}
The proof of Theorem~\ref{thm:N3} in Section~\ref{sec:N3} uses the substitution $u=\frac{r}{\sinh r}\,w$, the case $N=3$ of the transformation of Christianson and Marzuola \cite[Section~4]{CM}, also used by Mukherjee \cite{Mu}. On radial functions, it turns $-\Delta_{\mathbb B^3}-\La$ into $-\Delta$ on $\R^3$ and multiplies the nonlinearity by a weight smaller than $1$. Weinstein's inequality then gives (i), and a Pohozaev identity gives (ii) and (iii). The non-strict form of \eqref{eq:PGN} for $N=3$ is implicit in \cite[Section~2]{Mu}. For $N\ge4$, the transformation also produces a negative potential $V_N$, which enters the Pohozaev identity with the wrong sign.

Compared with \cite{CM,CMMT} and \cite{AS}, the results with prescribed mass for the pure power with $p\ge\bar p$ are new. For $2<p<\bar p$ we add to the large-mass existence the sharp threshold $a_*$, a second solution for every $a>a_*$, the sign of the multiplier, the masses for which $m(a)$ is attained (Corollary~\ref{cor:subcritmin}), and the uniqueness and asymptotics of ground states of large mass (Corollary~\ref{cor:large}). Our approach rests on the uniqueness theorem of \cite{MS}, so it is restricted to the pure power and to $N\ge3$. For $N=2$, uniqueness is known only for $\lambda\le\frac{2p}{(p+2)^2}<\La$ \cite[Theorem~1.3]{MS}, and we do not treat this case. For general nonlinearities and for problems with a potential on $\BN$, existence and multiplicity results have been obtained by variational methods \cite{AS,DDSgeometric,DDSAsymptotic,GGDprse,MDDA_ccm}, but we know of no uniqueness result for the unconstrained equation.

\smallskip
\textbf{The paper is organized as follows.} Section~\ref{sec:prelim} contains the preliminaries, including the conjugation of \cite{CM}. Section~\ref{sec:infimum} concerns $m(a)$ and proves Theorem~\ref{thm:A}(i)--(iv). Section~\ref{sec:thm1} proves Theorem~\ref{thm:branch}(i)--(iv), and Section~\ref{sec:masses} proves Theorem~\ref{thm:masses}, except its uniqueness statements, and describes the ground states for $p<\bar p$. Section~\ref{sec:second} proves Theorem~\ref{thm:A}(v), Section~\ref{sec:N3} proves Theorem~\ref{thm:N3}, and Section~\ref{sec:mono} proves Theorem~\ref{thm:branch}(v) and the uniqueness statements of Theorem~\ref{thm:masses}.

\medskip
\noindent\textbf{Notation.} We use the Poincar\'e ball model $\BN=\{x\in\RN:\ |x|<1\}$ with the metric $\big(\frac{2}{1-|x|^2}\big)^2|dx|^2$, whose volume element is $\dV=\big(\frac{2}{1-|x|^2}\big)^N dx$ \cite{Rat}. We write $d(x,y)$ for the hyperbolic distance and $r=d(x,0)=\log\frac{1+|x|}{1-|x|}$. For $r>0$, $B_r:=\{x\in\BN:\ d(x,0)<r\}$ is the geodesic ball of radius $r$ about the origin, and $|B_r|$ denotes its hyperbolic volume. In geodesic polar coordinates $(r,\theta)\in(0,\infty)\times\mathbb{S}^{N-1}$,
\[
\dV=\sinh^{N-1}r\,dr\,d\sigma(\theta),\qquad \sigma_{N-1}:=\int_{\mathbb{S}^{N-1}}d\sigma,
\]
where $d\sigma$ is the standard measure on $\mathbb{S}^{N-1}$. For a radial function $u$ (see Section~\ref{sec:radial}),
\[
|\nabla_{\BN}u|=|u'(r)|,\qquad \Delta_{\BN}u=u''(r)+(N-1)\coth r\,u'(r).
\]

We write $\|\cdot\|_q$ for the norm of $L^q(\BN)=L^q(\BN,\dV)$, and norms on $\RN$ are always written as $\|\cdot\|_{L^q(\RN)}$. The space $H^1(\BN)$ is the completion of $C_c^\infty(\BN)$ under the norm $\|u\|_{H^1}^2:=\|\nabla_{\BN}u\|_2^2+\|u\|_2^2$. Since $\BN$ is complete, this space coincides with $\{u\in L^2(\BN):\ |\nabla_{\BN}u|\in L^2(\BN)\}$ \cite{Hebey}. For $\lambda\le\La$ and $u\in H^1(\BN)$, we set
\[
\normlam{u}{\lambda}^2:=\|\nabla_{\BN}u\|_2^2-\lambda\|u\|_2^2 .
\]
By the Poincar\'e inequality \eqref{eq:poincare}, $\normL{u}^2\ge0$, and for $\lambda<\La$, $\normlam{\cdot}{\lambda}$ is a norm on $H^1(\BN)$ equivalent to $\|\cdot\|_{H^1}$ (Lemma~\ref{lem:equiv}).

We then set
\[
\Et(u):=\tfrac12\normL{u}^2-\tfrac1p\|u\|_p^p,\qquad \mt(a):=\inf_{S(a)}\Et .
\]
Since $\normL{u}^2=\|\nabla_{\BN}u\|_2^2-\La a^2$ for $u\in S(a)$, we have $\Et=E-\tfrac12\La a^2$ on $S(a)$ and $\mt(a)=m(a)-\tfrac12\La a^2$, where $m(a)$ is as defined in \eqref{eq:S}.

Unless its dependence is indicated, $C$ denotes a positive constant that depends only on $N$ and $p$ and may change from line to line.

\section{Preliminaries}\label{sec:prelim}
\subsection{Inequalities and the spectrum}
The bottom of the $L^2$-spectrum of $-\Delta_{\BN}$ is $\La=\frac{(N-1)^2}{4}$. Equivalently, for every $u\in H^1(\BN)$,
\begin{equation}\label{eq:poincare}
\int_{\BN}|\nabla_{\BN}u|^2\dV\ \ge\ \La\int_{\BN}u^2\dV .
\end{equation}
Denoting by $S_{N,q}>0$ the best constant in the Poincar\'e--Sobolev inequality (see \cite{MS}), we have, for every $q\in(2,2^*]$ and every $u\in H^1(\BN)$,
\begin{equation}\label{eq:ps}
S_{N,q}\,\|u\|_q^2\ \le\ \normL{u}^2 .
\end{equation}
Hence equality in \eqref{eq:poincare} holds only for $u=0$.
In particular, for $q=2^*$, dropping the term $-\La\|u\|_2^2$ yields the Sobolev inequality
\begin{equation}\label{eq:Sob}
S_N\,\|u\|_{2^*}^2\ \le\ \|\nabla_{\BN}u\|_2^2
\end{equation}
for every $u\in H^1(\BN)$, where $S_N:=S_{N,2^*}$.

For $p=\bar p=2+\frac4N$, we also use the sharp Gagliardo--Nirenberg inequality, which holds for every $u\in H^1(\BN)$,
\begin{equation}\label{eq:gnsharp}
\|u\|_p^p\ \le\ \frac p2\,\|Q\|_{L^2(\RN)}^{-4/N}\,\|u\|_2^{4/N}\,\|\nabla_{\BN}u\|_2^2 ,
\end{equation}
where $Q$ is the Euclidean ground state of Lemma~\ref{lem:Q}. On $\RN$ this is Weinstein's inequality \cite{W}, and equality holds for $u=Q$. On $\BN$ it is due to Mukherjee \cite{Mu}, who also proved that the constant is sharp and not attained. It also follows from \eqref{eq:PGNweak} below.

\begin{lemma}\label{lem:equiv}
Let $\bar\lambda\in[0,\La)$ and $c(\bar\lambda):=\tfrac12\min\big\{1-\tfrac{\bar\lambda}{\La},\ \La-\bar\lambda\big\}>0$. Then for every $\lambda\le\bar\lambda$ and every $u\in H^1(\BN)$,
\begin{equation*}
c(\bar\lambda)\,\|u\|_{H^1}^2\ \le\ \normlam{u}{\bar\lambda}^2\ \le\ \normlam{u}{\lambda}^2\ \le\ \big(1+|\lambda|\big)\|u\|_{H^1}^2 .
\end{equation*}
In particular, for every $\lambda<\La$, $\normlam{\cdot}{\lambda}$ is a norm on $H^1(\BN)$, equivalent to the $H^1$-norm.
\end{lemma}

\begin{proof}
The middle inequality holds because $\lambda\mapsto\normlam{u}{\lambda}^2$ is nonincreasing, and the last one because $\normlam{u}{\lambda}^2\le\|\nabla_{\BN}u\|_2^2+|\lambda|\,\|u\|_2^2$. For the first one, let $t:=\frac{\La-\bar\lambda}{1+\La}\in(0,1)$. By \eqref{eq:poincare},
\[
\normlam{u}{\bar\lambda}^2\ \ge\ t\,\|\nabla_{\BN}u\|_2^2+\big((1-t)\La-\bar\lambda\big)\|u\|_2^2\ =\ t\,\|u\|_{H^1}^2 ,
\]
and $t\ge\frac{\La-\bar\lambda}{2\La}\ge c(\bar\lambda)$, because $\La\ge1$ for $N\ge3$.
\end{proof}

\begin{lemma}\label{lem:interp}
Let $2<p<q\le 2^*$ and let $\theta\in(0,1)$ be given by $\frac1p=\frac{1-\theta}{2}+\frac{\theta}{q}$. Then for every $u\in H^1(\BN)$,
\begin{equation}\label{eq:interp}
\|u\|_p\le\|u\|_2^{1-\theta}\|u\|_q^{\theta}.
\end{equation}
For $q=2^*$, one has $\theta p=\frac{N(p-2)}{2}$, and \eqref{eq:Sob} gives
\begin{equation}\label{eq:gn1}
\|u\|_p^p\ \le\ S_N^{-\theta p/2}\,\|u\|_2^{(1-\theta)p}\,\|\nabla_{\BN}u\|_2^{\theta p} ,
\qquad \theta p=\tfrac{N(p-2)}{2}\
\begin{cases}<2,& p<\bar p,\\ =2,& p=\bar p,\\ >2,& p>\bar p.\end{cases}
\end{equation}
 Moreover, \eqref{eq:ps} with $q=2^*$ gives
\begin{equation}\label{eq:gn2}
\|u\|_p^p\ \le\ S_N^{-\theta p/2}\,\|u\|_2^{(1-\theta)p}\,\normL{u}^{\theta p} .
\end{equation}
\end{lemma}

\begin{proof}
Inequality \eqref{eq:interp} is H\"older's inequality with the conjugate exponents $\frac{2}{(1-\theta)p}$ and $\frac{q}{\theta p}$. Raising it to the power $p$ with $q=2^*$ and using \eqref{eq:Sob} and \eqref{eq:ps} gives \eqref{eq:gn1} and \eqref{eq:gn2}. The three cases in \eqref{eq:gn1} follow from $\theta p-2=\frac N2(p-\bar p)$.
\end{proof}

\subsection{Radial functions}\label{sec:radial}

We call a function $u$ on $\BN$ radial (about the origin) if it is constant on every geodesic sphere $\{x:\ d(x,0)=r\}$, $r>0$. Since $d(x,0)=2\,\mathrm{artanh}\,|x|$, this sphere is the Euclidean sphere $\{x:\ |x|=\tanh\frac r2\}$, also centered at $0$. Thus a radial function on $\BN$ can also be seen as a radial function about $0$ in the Euclidean sense. For such $u$, we write $u(x)=u(r)$, where $r=d(x,0)$. Set
\[
H^1_{\mathrm{rad}}(\BN):=\{u\in H^1(\BN):\ u \text{ is radial}\},
\]
which is a closed subspace of $H^1(\BN)$. The following compactness lemma is a variant of one in \cite{BS}.

\begin{lemma}\label{lem:compact}
Let $q\in(2,2^*)$, and let $(u_n)$ be a bounded sequence in $H^1(\BN)$ consisting of nonnegative radial functions such that $r\mapsto u_n(r)$ is nonincreasing for every $n$. Then there exist a subsequence, still denoted by $(u_n)$, and a function $u\in H^1_{\mathrm{rad}}(\BN)$ such that $u_n\rightharpoonup u$ weakly in $H^1(\BN)$, $u_n\to u$ in $L^q(\BN)$, and $u_n\to u$ a.e.
\end{lemma}

\begin{proof}
If $v\ge0$ is radially nonincreasing, then $v(r)^2\,|B_r|\le\int_{B_r}v^2\dV\le\|v\|_2^2$, and $|B_r|=\sigma_{N-1}\int_0^r\sinh^{N-1}t\,dt\ge C(N)e^{(N-1)r}$ for $r\ge1$. Hence
\begin{equation}\label{eq:strauss}
v(r)\ \le\ C(N) \,\,\|v\|_2\,e^{-\frac{N-1}{2}r},\quad r\ge1.
\end{equation}
Since $(u_n)$ is bounded in $H^1(\BN)$, a subsequence converges weakly in $H^1(\BN)$ to some $u$. By the Rellich--Kondrachov theorem on the closed geodesic balls $\overline{B_R}$, $u_n\to u$ in $L^q(B_R)$ for every $R$. By \eqref{eq:strauss},
\[
\int_{\BN\setminus B_R}u_n^q\dV\ \le\ \Big(\sup_{r>R}u_n\Big)^{q-2}\|u_n\|_2^2\ \le\ C\,e^{-\frac{(N-1)(q-2)}{2}R}
\]
uniformly in $n$. Passing to the limit $n\to\infty$ on $B_{R'}\setminus B_R$ and then letting $R'\to\infty$ shows that the same bound holds for $u$, which gives $u_n\to u$ in $L^q(\BN)$. A further subsequence converges a.e. Finally, $u\in H^1_{\mathrm{rad}}(\BN)$ because $H^1_{\mathrm{rad}}(\BN)$ is a closed subspace.
\end{proof}

\begin{lemma}\label{lem:helly}
Let $(u_n)$ and $u$ be as in Lemma~\ref{lem:compact}. Then, up to a subsequence, $u$ has a representative $u=\varphi(d(\cdot,0))$, where $\varphi\ge0$ is nonincreasing on $(0,\infty)$, and $u_n(x)\to u(x)$ for every $x\neq0$.
\end{lemma}
\begin{proof}
Write $u_n=\varphi_n(d(\cdot,0))$ with $\varphi_n\ge0$ nonincreasing. By the bound preceding \eqref{eq:strauss}, the $\varphi_n$ are uniformly bounded on $[\delta,\infty)$ for every $\delta>0$. Helly's selection theorem on $[\tfrac1k,k]$ and a diagonal argument in $k$ give a subsequence with $\varphi_n\to\varphi$ on $(0,\infty)$, where $\varphi\ge0$ is nonincreasing and $\varphi(d(\cdot,0))=u$ a.e.
\end{proof}

\begin{lemma}[Symmetrization]\label{lem:symm}
For $u\in H^1(\BN)$, let $u^*$ denote the hyperbolic Schwarz symmetrization of $u$, i.e., the radially symmetric-decreasing rearrangement of $|u|$ with respect to the hyperbolic volume. Then $\|u^*\|_q=\|u\|_q$ for all $q\in[2,2^*]$, and $\|\nabla_{\BN}u^*\|_2\le\|\nabla_{\BN}u\|_2$.
\end{lemma}

\begin{proof}
The equality of the $L^q$-norms holds because $u^*$ and $|u|$ are equimeasurable. The gradient inequality is the P\'olya--Szeg\H o principle on $\BN$ (refer to \cite[Section~7.6]{Baern}, and \cite{BrSo,guptaSreenadhChoquard}).
\end{proof}

\subsection{The Euclidean ground state}

\begin{lemma}\label{lem:Q}
Let $N\ge3$ and $2<p<2^*$. There exists a unique positive radial solution $Q\in H^1(\RN)$ of
\begin{equation}\label{eq:Qeq}
-\Delta Q+Q=Q^{p-1}\quad\text{in }\RN .
\end{equation}
Moreover, $Q$ is decreasing in $s=|y|$, and there are $C,c_Q>0$ such that $Q(s)+|Q'(s)|\le C\,e^{-c_Qs}$ for $s\ge0$. Setting $\kappa:=\tfrac1p\|Q\|_{L^p(\RN)}^p$, we have
\begin{equation}\label{eq:pohozaev}
\|\nabla Q\|_{L^2(\RN)}^2=\frac{N(p-2)}{2}\,\kappa,
\qquad
\|Q\|_{L^2(\RN)}^2=\frac{2N-(N-2)p}{2}\,\kappa.
\end{equation}
For $p=2+\tfrac4N$ these identities become $\tfrac12\|\nabla Q\|_{L^2(\RN)}^2=\kappa$ and $\|Q\|_{L^2(\RN)}^2=\frac{4}{N}\kappa$.
\end{lemma}

\begin{proof}
Existence is due to Strauss \cite{Str} and Berestycki--Lions \cite{BL1}. A positive radial solution in $H^1(\RN)$ is of class $C^2$ and tends to $0$ at infinity \cite{Str}, so its profile solves the boundary value problem of Kwong \cite{Kw}, and uniqueness follows. By \cite[Theorem~2]{GNN}, $Q$ is strictly decreasing in the distance to its maximum point, which is $0$ because $Q$ is radial. The exponential decay of $Q$ and $\nabla Q$ is \cite[Theorem~8.1.1]{Caz}. Finally, the Nehari identity $\|\nabla Q\|_{L^2(\RN)}^2+\|Q\|_{L^2(\RN)}^2=p\kappa$ and the Pohozaev identity $\tfrac{N-2}{2}\|\nabla Q\|_{L^2(\RN)}^2+\tfrac N2\|Q\|_{L^2(\RN)}^2=N\kappa$ \cite{BL1} give \eqref{eq:pohozaev}.
\end{proof}

\subsection{The unconstrained equation}

\begin{theorem}[\cite{MS}, see also \cite{BS}]\label{thm:MS}
Let $N\ge3$ and $2<p<2^*$.
\begin{enumerate}[(a)]
\item If $\lambda>\La$, equation \eqref{eq:uncon} has no positive solution. If $\lambda=\La$, equation \eqref{eq:uncon} has no positive solution in $H^1(\BN)$ \cite[Theorem~1.1]{MS}.
\item If $\lambda<\La$, equation \eqref{eq:uncon} has a positive solution $U_\lambda\in H^1(\BN)$ \cite[Theorem~1.4]{MS}.
\item For every $\lambda<\La$, equation \eqref{eq:uncon} has at most one positive solution in $H^1(\BN)$, up to hyperbolic isometries \cite[Theorem~1.3]{MS}.
\item Every positive solution $u\in H^1(\BN)$ of \eqref{eq:uncon} with $\lambda<\La$ is radially symmetric-decreasing about some point of $\BN$ and decays exponentially \cite[Theorem~2.1, Lemmas~3.2 and~3.4]{MS}.

\end{enumerate}
\end{theorem}

From now on, $U_\lambda$ denotes the solution of Theorem~\ref{thm:MS}(b), normalized to be radially symmetric-decreasing about the origin. This normalization is possible because, by Theorem~\ref{thm:MS}(d), $U_\lambda$ is radially symmetric-decreasing about some point $x_0\in\BN$, and there is an isometry of $\BN$ mapping $0$ to $x_0$. Since $\|\cdot\|_2$, $\|\cdot\|_p$ and $\normlam{\cdot}{\lambda}$ are invariant under isometries, the quantities
\[
M(\lambda)=\|U_\lambda\|_2^2,\qquad P(\lambda)=\|U_\lambda\|_p^p
\]
do not depend on the normalization and are well defined by Theorem \ref{thm:MS}(c).

\subsection{The variational characterization of the branch}

For $\lambda\le\La$, define
\begin{equation}\label{eq:Slam}
S_\lambda:=\inf\Big\{\frac{\normlam{u}{\lambda}^2}{\|u\|_p^2}:\ u\in H^1(\BN)\setminus\{0\}\Big\}.
\end{equation}
By \eqref{eq:ps} and the monotonicity of $\lambda\mapsto\normlam{u}{\lambda}$,
\begin{equation}\label{eq:Slower}
S_\lambda\ \ge\ S_\La\ =\ S_{N,p}\ >\ 0\qquad\text{for every }\lambda\le\La .
\end{equation}

\begin{lemma}\label{lem:Sprop}
The function $\lambda\mapsto S_\lambda$ is finite, positive, nonincreasing and concave on $(-\infty,\La]$. In particular, it is continuous on $(-\infty,\La)$.
\end{lemma}

\begin{proof}
By \eqref{eq:Slower}, $0<S_{N,p}\le S_\lambda<\infty$. Moreover, $S_\lambda$ is the infimum over $u\neq0$ of the affine nonincreasing functions $\lambda\mapsto\normlam{u}{\lambda}^2/\|u\|_p^2$, hence concave and nonincreasing, and therefore continuous on the interior $(-\infty,\La)$.
\end{proof}

\begin{lemma}\label{lem:Sattained}
Let $N\ge3$, $2<p<2^*$ and $\lambda<\La$. Then the infimum \eqref{eq:Slam} is attained, and
\begin{equation}\label{eq:branchid}
\normlam{U_\lambda}{\lambda}^2\ =\ \|U_\lambda\|_p^p\ =\ P(\lambda)\ =\ S_\lambda^{\frac{p}{p-2}} .
\end{equation}
\end{lemma}

\begin{proof}
By \cite[Theorem 5.1]{MS}, the infimum \eqref{eq:Slam} is attained at some $w$. Replacing $w$ by $|w|/\|w\|_p$, we may assume $w\ge0$, $\|w\|_p=1$ and $\normlam{w}{\lambda}^2=S_\lambda$.

Since $w$ minimizes the quotient, $\|w\|_p=1$ and $\normlam{w}{\lambda}^2=S_\lambda$, the Euler--Lagrange equation of $w$ reads
\[
\int_{\BN}\big(\nabla_{\BN}w\cdot\nabla_{\BN}\varphi-\lambda w\varphi\big)\dV\ =\ S_\lambda\int_{\BN}w^{p-1}\varphi\dV\qquad\text{for every }\varphi\in H^1(\BN).
\]
Define $u:=S_\lambda^{\frac{1}{p-2}}\,w$. Then $u\ge0$, $u\neq0$, and $u$ is a weak solution of $-\Delta_{\BN}u=\lambda u+u^{p-1}$. Moreover, $u\in C^{2,\vartheta}_{\rm loc}(\BN)$ for some $\vartheta\in(0,1)$, by the standard elliptic bootstrap in coordinate balls \cite[Chapters~6, 8 and~9]{GT}, which applies because $u\in L^{2^*}$ and $p<2^*$. The same bootstrap applies to every weak solution in $H^1(\BN)$ of \eqref{eq:P}, and we refer to it below. Since $-\Delta_{\BN}u+|\lambda|u=(\lambda+|\lambda|)u+u^{p-1}\ge0$, the strong maximum principle and $\|w\|_p=1$ give $u>0$ on $\BN$.

By Theorem~\ref{thm:MS}(b) and (c), $u$ coincides with $U_\lambda$ up to an isometry. Thus
\[
\|U_\lambda\|_p^p=\|u\|_p^p=S_\lambda^{\frac{p}{p-2}}\|w\|_p^p=S_\lambda^{\frac{p}{p-2}},
\qquad
\normlam{U_\lambda}{\lambda}^2=\normlam{u}{\lambda}^2=S_\lambda^{\frac{2}{p-2}}\,S_\lambda=S_\lambda^{\frac{p}{p-2}} .
\]
This proves \eqref{eq:branchid}. 
\end{proof}

\begin{remark}
By \eqref{eq:branchid} and \eqref{eq:Slower}, the branch never degenerates, i.e.,
\begin{equation}\label{eq:nondeg}
\|U_\lambda\|_p^{p-2}\ =\ S_\lambda\ \ge\ S_\La\ >\ 0\quad\text{uniformly in }\lambda<\La .
\end{equation}
\end{remark}
\subsection{The conjugation of Christianson and Marzuola}\label{sec:conj}

We identify a radial function on $\BN$ or on $\RN$ with its profile, a function of $r=d(x,0)$ or of $r=|y|$. Set
\[
V_N(r):=\frac{(N-1)(N-3)}{4}\Big(\frac1{\sinh^2r}-\frac1{r^2}\Big),\qquad \Upsilon_N(r):=\Big(\frac r{\sinh r}\Big)^{\frac{(N-1)(p-2)}{2}},\qquad r>0 .
\]
Then $0<\Upsilon_N<1$ on $(0,\infty)$, $V_3\equiv0$, and since $\sinh r\ge r$ and $r^{-2}-\sinh^{-2}r\le\frac13$,
\begin{equation}\label{eq:VN}
-\frac{(N-1)(N-3)}{4}\,\min\Big\{\frac13,\ \frac1{r^2}\Big\}\ \le\ V_N(r)\ \le\ 0 .
\end{equation}
Moreover, for $N\ge4$, $V_N$ is increasing on $(0,\infty)$ \cite[Lemma~4.1]{CM}. The following lemma is the transformation $w\mapsto\big(\frac r{\sinh r}\big)^{\frac{N-1}{2}}w$ of \cite[Section~4]{CM} (see also \cite{Mu}), read backwards.

\begin{lemma}\label{lem:conjN}
For a radial $u\in H^1(\BN)$, set $\hat u(y):=\big(\frac{\sinh|y|}{|y|}\big)^{\frac{N-1}{2}}u(|y|)$ for $y\in\RN\setminus\{0\}$. Then $\hat u\in H^1(\RN)$, $\|\hat u\|_{L^2(\RN)}=\|u\|_2$, and
\begin{equation}\label{eq:conjN}
\normL{u}^2=\|\nabla\hat u\|_{L^2(\RN)}^2+\int_{\RN}V_N(|y|)\,\hat u^2\,dy,\qquad \|u\|_p^p=\int_{\RN}\Upsilon_N(|y|)\,|\hat u|^p\,dy .
\end{equation}
\end{lemma}

\begin{proof}
Let $c_N:=\frac{N-1}{2}$, so that $\La=c_N^2$ and $c_N(c_N-1)=\frac{(N-1)(N-3)}{4}$. First, let $u$ be radial, smooth and compactly supported, and set $f(r):=u(r)\sinh^{c_N}r$, so that $f(r)=O(r^{c_N})$ as $r\to0$. From $u'\sinh^{c_N}r=f'-c_Nf\coth r$ we get
\[
u'^2\sinh^{N-1}r=f'^2-c_N(f^2)'\coth r+c_N^2f^2\coth^2r .
\]
Since $f^2\coth r\to0$ as $r\to0$, an integration by parts gives
\[
\int_0^\infty(f^2)'\coth r\,dr=\int_0^\infty\frac{f^2}{\sinh^2r}\,dr .
\]
With $\coth^2r=1+\sinh^{-2}r$ and $\int_0^\infty u^2\sinh^{N-1}r\,dr=\int_0^\infty f^2\,dr$, we obtain
\[
\int_0^\infty\big(u'^2-\La u^2\big)\sinh^{N-1}r\,dr=\int_0^\infty\Big(f'^2+c_N(c_N-1)\,\frac{f^2}{\sinh^2r}\Big)\,dr .
\]
Since $\hat u=f/r^{c_N}$, the same computation with $r$ in place of $\sinh r$, now with $f^2/r\to0$ as $r\to0$, gives
\[
\int_0^\infty\hat u'^2\,r^{N-1}\,dr=\int_0^\infty\Big(f'^2+c_N(c_N-1)\,\frac{f^2}{r^2}\Big)\,dr .
\]
We subtract the two identities, use $f^2=\hat u^2r^{N-1}$ and multiply by $\sigma_{N-1}$. This gives the first identity in \eqref{eq:conjN}. The identities for the $L^2$-norm and the $L^p$-norm follow from $u=(r/\sinh r)^{c_N}\hat u$ and $\dV=\sinh^{N-1}r\,dr\,d\sigma$.

For a general radial $u\in H^1(\BN)$, we choose radial $u_n\in C_c^\infty(\BN)$ with $u_n\to u$ in $H^1(\BN)$, which exist by density and averaging over the rotations about $0$. By \eqref{eq:conjN} for $u_n-u_m$, the boundedness of $V_N$ and $\|\hat u_n-\hat u_m\|_{L^2(\RN)}=\|u_n-u_m\|_2$, the sequence $(\hat u_n)$ is a Cauchy sequence in $H^1(\RN)$, and its limit is $\hat u$, because a subsequence of $(u_n)$ converges a.e. Letting $n\to\infty$ in \eqref{eq:conjN} for $u_n$ gives \eqref{eq:conjN} for $u$, since $u_n\to u$ in $L^p(\BN)$, $\hat u_n\to\hat u$ in $L^p(\RN)$ and $0<\Upsilon_N\le1$.
\end{proof}

\section{The constrained infimum $m(a)$}\label{sec:infimum}
We first show that $m(a)\le\frac12\La a^2$ for all masses and all exponents, and then prove Theorem~\ref{thm:A}(i)--(iv).

\begin{proposition}\label{prop:upper}
Let $N\ge3$ and $2<p<2^*$. For every $a>0$, $m(a)\le\tfrac12\La a^2$, i.e., $\mt(a)\le0$.
\end{proposition}

\begin{proof}
Write $\beta:=\tfrac{N-1}{2}$, so that $\La=\beta^2$, and for $\varepsilon>0$ set $v_\varepsilon(r):=e^{-(\beta+\varepsilon)r}$. Then $v_\varepsilon$ is Lipschitz and radial, and $|\nabla_{\BN}v_\varepsilon|^2=(\beta+\varepsilon)^2v_\varepsilon^2$ pointwise. Using $\sinh^{N-1}r=2^{1-N}e^{(N-1)r}(1-e^{-2r})^{N-1}$, we obtain
\[
\|v_\varepsilon\|_2^2=\sigma_{N-1}2^{1-N}\int_0^\infty e^{-2\varepsilon r}(1-e^{-2r})^{N-1}\,dr
=\sigma_{N-1}2^{1-N}\Big(\frac{1}{2\varepsilon}+O(1)\Big)\quad\text{as }\varepsilon\to0^+,
\]
because $(1-e^{-2r})^{N-1}=1+O(e^{-2r})$, with the $O(e^{-2r})$ part integrable uniformly in $\varepsilon$. In particular, $v_\varepsilon\in H^1(\BN)$ and $\|\nabla_{\BN}v_\varepsilon\|_2^2=(\beta+\varepsilon)^2\|v_\varepsilon\|_2^2$. Similarly, since $p>2$,
\begin{align*}
\|v_\varepsilon\|_p^p&=\sigma_{N-1}2^{1-N}\int_0^\infty e^{-((p-2)\beta+p\varepsilon)r}(1-e^{-2r})^{N-1}\,dr\\
&\le\sigma_{N-1}2^{1-N}\int_0^\infty e^{-(p-2)\beta r}\,dr=:C_0<\infty
\end{align*}
for every $\varepsilon\in(0,1]$. Let $u_\varepsilon:=\dfrac{a}{\|v_\varepsilon\|_2}\,v_\varepsilon\in S(a)$. Then
\[
E(u_\varepsilon)=\frac12(\beta+\varepsilon)^2a^2-\frac{a^p}{p}\,\frac{\|v_\varepsilon\|_p^p}{\|v_\varepsilon\|_2^{p}}
=\frac12(\beta+\varepsilon)^2a^2-O\big(\varepsilon^{p/2}\big)\ \xrightarrow[\varepsilon\to0^+]{}\ \frac12\La a^2 .
\]
Hence $m(a)\le\tfrac12\La a^2$.
\end{proof}

\subsection{Proof of Theorem \ref{thm:A}(i) and (ii)}\label{sec:A}
Throughout this subsection $p=2+\tfrac4N$, and we set
\[
k(a):=\Big(\frac{a}{\|Q\|_{L^2(\RN)}}\Big)^{4/N}.
\]
Then \eqref{eq:gnsharp} reads
\begin{equation}\label{eq:gn1crit}
\tfrac1p\|u\|_p^p\ \le\ \tfrac12\,k(a)\,\|\nabla_{\BN}u\|_2^2\qquad\text{for every }u\in S(a).
\end{equation}

The second value in the definition of $a_1$ and the lower bound in Theorem~\ref{thm:A}(ii) come from the conjugation of Section~\ref{sec:conj}.

\begin{proposition}\label{prop:allN}
Let $N\ge3$ and $p=\bar p$.
\begin{enumerate}[(a)]
\item If $0<a\le(N-2)^{-N/2}\|Q\|_{L^2(\RN)}$, then $E(u)>\tfrac12\La a^2$ for every $u\in S(a)$. Hence $m(a)=\tfrac12\La a^2$, and the infimum is not attained.
\item For every $u\in H^1(\BN)\setminus\{0\}$,
\begin{equation}\label{eq:PGNweak}
\|u\|_p^p\ <\ \frac p2\,\|Q\|_{L^2(\RN)}^{-4/N}\,\|u\|_2^{4/N}\Big(\|\nabla_{\BN}u\|_2^2-\frac{N(N-1)}{6}\,\|u\|_2^2\Big).
\end{equation}
Consequently, $m(a)\ge\frac12\La a^2-\frac{(N-1)(N-3)}{24}\,k(a)\,a^2$ for $0<a\le\|Q\|_{L^2(\RN)}$.
\end{enumerate}
\end{proposition}

\begin{proof}
Let $u\in S(a)$. By Lemma~\ref{lem:symm}, $u^*\in S(a)$, $\|u^*\|_p=\|u\|_p$ and $\normL{u^*}\le\normL{u}$, so $\Et(u)\ge\Et(u^*)$. Let $w:=\widehat{u^*}$. By Lemma~\ref{lem:conjN}, $\|w\|_{L^2(\RN)}=a$ and
\[
\Et(u^*)=\frac12\|\nabla w\|_{L^2(\RN)}^2+\frac12\int_{\RN}V_N\,w^2\,dy-\frac1p\int_{\RN}\Upsilon_N\,w^p\,dy.
\]
Weinstein's inequality \cite{W}, that is, \eqref{eq:gnsharp} on $\RN$, gives $\frac1p\|w\|_{L^p(\RN)}^p\le\frac12k(a)\|\nabla w\|_{L^2(\RN)}^2$.

(a) By \eqref{eq:VN} and Hardy's inequality $\int_{\RN}|y|^{-2}w^2\,dy\le\frac{4}{(N-2)^2}\|\nabla w\|_{L^2(\RN)}^2$,
\[
\|\nabla w\|_{L^2(\RN)}^2+\int_{\RN}V_N\,w^2\,dy\ \ge\ \Big(1-\frac{(N-1)(N-3)}{(N-2)^2}\Big)\|\nabla w\|_{L^2(\RN)}^2=\frac{1}{(N-2)^2}\,\|\nabla w\|_{L^2(\RN)}^2 .
\]
Hence
\[
\Et(u^*)\ \ge\ \frac12\Big(\frac1{(N-2)^2}-k(a)\Big)\|\nabla w\|_{L^2(\RN)}^2+\frac1p\int_{\RN}(1-\Upsilon_N)\,w^p\,dy .
\]
The last integral is positive, because $\Upsilon_N<1$ and $w\neq0$. So $\Et(u)>0$ whenever $k(a)\le(N-2)^{-2}$, that is, $a\le(N-2)^{-N/2}\|Q\|_{L^2(\RN)}$, and Proposition~\ref{prop:upper} gives $m(a)=\tfrac12\La a^2$, with the infimum not attained.

(b) Let $u\neq0$ and $a:=\|u\|_2$. By \eqref{eq:VN}, $V_N+\La\ge\La-\frac{(N-1)(N-3)}{12}=\frac{N(N-1)}{6}$. Since $\normL{u^*}^2=\|\nabla_{\BN}u^*\|_2^2-\La a^2$ and $\|\nabla_{\BN}u^*\|_2\le\|\nabla_{\BN}u\|_2$, Lemma~\ref{lem:conjN} gives
\[
\|\nabla w\|_{L^2(\RN)}^2=\|\nabla_{\BN}u^*\|_2^2-\int_{\RN}(V_N+\La)\,w^2\,dy\ \le\ \|\nabla_{\BN}u\|_2^2-\frac{N(N-1)}{6}\,a^2 .
\]
Since $\Upsilon_N<1$ on $(0,\infty)$ and $w\neq0$, we have $\|u\|_p^p=\|u^*\|_p^p=\int_{\RN}\Upsilon_N\,w^p\,dy<\|w\|_{L^p(\RN)}^p$, and Weinstein's inequality gives \eqref{eq:PGNweak}. Now let $0<a\le\|Q\|_{L^2(\RN)}$ and $u\in S(a)$. By \eqref{eq:PGNweak}, \eqref{eq:poincare} and $k(a)\le1$,
\[
E(u)\ >\ \frac12\big(1-k(a)\big)\|\nabla_{\BN}u\|_2^2+\frac{N(N-1)}{12}\,k(a)\,a^2\ \ge\ \frac12\La a^2-\frac{(N-1)(N-3)}{24}\,k(a)\,a^2 .\qedhere
\]
\end{proof}

For $N=3$ we have $\frac{N(N-1)}{6}=\La$, and \eqref{eq:PGNweak} is \eqref{eq:PGN} with strict inequality. For $N\ge4$, \eqref{eq:PGNweak} differs from \eqref{eq:PGN} by $\frac{(N-1)(N-3)}{12}\|u\|_2^2=\sup(-V_N)\,\|u\|_2^2$ inside the bracket. Since $\frac{N(N-1)}6>0$, \eqref{eq:PGNweak} also implies \eqref{eq:gnsharp}, with strict inequality.

\begin{proof}[Proof of Theorem \ref{thm:A}(i) and (ii)]
By \eqref{eq:gn1crit}, for every $u\in S(a)$,
\begin{equation}\label{eq:coercive}
E(u)\ \ge\ \tfrac12\big(1-k(a)\big)\|\nabla_{\BN}u\|_2^2 .
\end{equation}
In particular, $E\ge0$ on $S(a)$ if $a\le\|Q\|_{L^2(\RN)}$, and $E$ is coercive on $S(a)$ if $a<\|Q\|_{L^2(\RN)}$. The lower bound in (ii) is Proposition~\ref{prop:allN}(b), and the upper bound is Proposition~\ref{prop:upper}.

\smallskip
\noindent
 We now prove (i). For $p=\bar p$ we have $\theta p=2$ and $(1-\theta)p=\frac4N$ in \eqref{eq:gn2}. Moreover, \eqref{eq:interp} is strict for $u\neq0$, since equality in H\"older's inequality would force $|u|=c\chi_A$ for a constant $c>0$ and a measurable set $A$, and such a function belongs to $H^1(\BN)$ only if it vanishes. Hence $\|u\|_p^p<S_N^{-1}a^{4/N}\normL{u}^2$ for every $u\in S(a)$, and so, if $a\le\big(\frac p2S_N\big)^{N/4}$,
\[
\Et(u)\ >\ \Big(\frac12-\frac{a^{4/N}}{p\,S_N}\Big)\normL{u}^2\ \ge\ 0\qquad\text{for every }u\in S(a).
\]
If $a\le(N-2)^{-N/2}\|Q\|_{L^2(\RN)}$, then $\Et>0$ on $S(a)$ by Proposition~\ref{prop:allN}(a). In both cases $E(u)>\tfrac12\La a^2$ for every $u\in S(a)$. Together with Proposition \ref{prop:upper}, this gives $m(a)=\tfrac12\La a^2$, and the infimum is not attained. Finally, $a_1\le\|Q\|_{L^2(\RN)}$ because $m(a)=-\infty$ for $a>\|Q\|_{L^2(\RN)}$ by (iii), whose proof below does not use (i), and $a_1=\|Q\|_{L^2(\R^3)}$ for $N=3$ because then $(N-2)^{-N/2}=1$.\qedhere
\end{proof}

\subsection{The exponents $p\neq\bar p$ and large masses at $p=\bar p$}

\begin{proposition}\label{thm:B}
Let $N\ge3$.
\begin{enumerate}[(i)]
\item If $2<p<2+\tfrac4N$, then $E$ is coercive on $S(a)$ and $-\infty<m(a)\le\tfrac12\La a^2$ for every $a>0$.
\item If $2+\tfrac4N<p<2^*$, then $m(a)=-\infty$ for every $a>0$.
\end{enumerate}
\end{proposition}
We prove this proposition and Theorem~\ref{thm:A}(iii).

The following elementary lemma allows us to convert hyperbolic integrals of concentrated profiles into Euclidean ones.

\begin{lemma}\label{lem:polar}
There exists $C_N>0$ such that $\,r^{N-1}\le\sinh^{N-1}r\le r^{N-1}(1+C_Nr^2)\,$ for $r\in[0,1]$. Consequently, for every measurable radial function $g\ge0$ supported in $\{r\le1\}$,
\[
\sigma_{N-1}\int_0^1 g(r)\,r^{N-1}\,dr\ \le\ \int_{\BN}g\dV\ \le\ \sigma_{N-1}\int_0^1 g(r)\,r^{N-1}(1+C_Nr^2)\,dr .
\]
\end{lemma}

\begin{proof}
We have $\sinh r=r\big(1+\rho(r)\big)$ with $0\le\rho(r)=\sum_{k\ge1}\frac{r^{2k}}{(2k+1)!}\le\tfrac15r^2$ for $r\in[0,1]$. This gives the first claim, and the second follows by integrating in geodesic polar coordinates.
\end{proof}

\noindent
 We now set up the concentration family used in the proofs. Fix $\varphi\in C^\infty_c([0,1))$ radial with $\varphi\equiv1$ on $[0,\tfrac12]$, $0\le\varphi\le1$, and $|\varphi'|\le4$. For $\varepsilon\in(0,1)$, define the radial functions
\begin{equation*}
w_\varepsilon(r):=\varphi(r)\,\varepsilon^{-N/2}Q\big(r/\varepsilon\big),\qquad
u_\varepsilon:=\frac{a}{\|w_\varepsilon\|_2}\,w_\varepsilon\ \in S(a).
\end{equation*}
All the integrands below are supported in $\{r\le1\}$, so Lemma~\ref{lem:polar} applies. On $\{r\ge\tfrac12\}$ we have $r/\varepsilon\ge\frac1{2\varepsilon}$, so Lemma~\ref{lem:Q} gives $Q(r/\varepsilon)+|Q'(r/\varepsilon)|\le Ce^{-c_Q/(2\varepsilon)}$. Hence all contributions from $\{r\ge\tfrac12\}$, and in particular, all terms containing $\varphi'$, are $O(e^{-c/\varepsilon})$ for some $c>0$. For the remaining terms we substitute $s=r/\varepsilon$. For the gradient term we use $|\nabla_{\BN}w_\varepsilon|=|w_\varepsilon'(r)|$. Then
\begin{align}
\|w_\varepsilon\|_2^2
&=\sigma_{N-1}\int_0^\infty \varphi^2\,\varepsilon^{-N}Q(r/\varepsilon)^2\,r^{N-1}\big(1+O(r^2)\big)\,dr
=\|Q\|_{L^2(\RN)}^2\big(1+O(\varepsilon^2)\big),\label{eq:mass-exp}\\
\|\nabla_{\BN}w_\varepsilon\|_2^2
&=\sigma_{N-1}\int_0^\infty \varphi^2\,\varepsilon^{-N-2}Q'(r/\varepsilon)^2\,r^{N-1}\big(1+O(r^2)\big)\,dr+O(e^{-c/\varepsilon})\notag\\
&=\varepsilon^{-2}\|\nabla Q\|_{L^2(\RN)}^2\big(1+O(\varepsilon^2)\big),\label{eq:grad-exp}\\
\|w_\varepsilon\|_p^p
&=\sigma_{N-1}\int_0^\infty \varphi^p\,\varepsilon^{-\frac{Np}{2}}Q(r/\varepsilon)^p\,r^{N-1}\big(1+O(r^2)\big)\,dr\notag\\
&=\varepsilon^{-\frac{N(p-2)}{2}}\|Q\|_{L^p(\RN)}^p\big(1+O(\varepsilon^2)\big),\label{eq:p-exp}
\end{align}
as $\varepsilon\to0$. 
By \eqref{eq:mass-exp},
\[
\frac{a}{\|w_\varepsilon\|_2}=t\big(1+O(\varepsilon^2)\big),\qquad t:=\frac{a}{\|Q\|_{L^2(\RN)}} .
\]
 \begin{proof}[Proof of Theorem \ref{thm:A}(iii)]
Here $p=2+\tfrac4N$, so \eqref{eq:grad-exp} and \eqref{eq:p-exp} carry the same power $\varepsilon^{-2}$. Since $\tfrac12\|\nabla Q\|_{L^2(\RN)}^2=\kappa$ and $\tfrac1p\|Q\|_{L^p(\RN)}^p=\kappa$ by Lemma~\ref{lem:Q},
\begin{align*}
E(u_\varepsilon)&=\frac{t^2}{2}\big(1+O(\varepsilon^2)\big)\Big(\varepsilon^{-2}\|\nabla Q\|_{L^2(\RN)}^2+O(1)\Big)-\frac{t^p}{p}\big(1+O(\varepsilon^2)\big)\varepsilon^{-2}\Big(\|Q\|_{L^p(\RN)}^p+O(\varepsilon^2)\Big)\\
&=\varepsilon^{-2}\,\kappa\,(t^2-t^p)+O(1).
\end{align*}
If $a>\|Q\|_{L^2(\RN)}$, then $t>1$, and since $p>2$, we have $t^2-t^p<0$. Hence $E(u_\varepsilon)\to-\infty$ as $\varepsilon\to0$, and $m(a)=-\infty$.
\end{proof}
\begin{proof}[Proof of Proposition \ref{thm:B}]
\emph{(i)} Let $2<p<2+\tfrac4N$ and $u\in S(a)$. By \eqref{eq:gn1}, with $\theta p=\tfrac{N(p-2)}{2}<2$,
\[
\frac1p\|u\|_p^p\ \le\ C(N,p)\,a^{(1-\theta)p}\,\|\nabla_{\BN}u\|_2^{\theta p}.
\]
Since $\theta p<2$, Young's inequality gives $C\,a^{(1-\theta)p}X^{\theta p}\le\tfrac14X^2+C(a,N,p)$ for all $X\ge0$. Hence
\[
E(u)\ \ge\ \tfrac14\|\nabla_{\BN}u\|_2^2-C(a,N,p)\quad\text{for every }u\in S(a),
\]
so $E$ is coercive on $S(a)$ and $m(a)\ge-C(a,N,p)>-\infty$. The upper bound $m(a)\le\tfrac12\La a^2$ is Proposition~\ref{prop:upper}.

\smallskip
\noindent
\emph{(ii)} Let $2+\tfrac4N<p<2^*$. By \eqref{eq:grad-exp} and \eqref{eq:p-exp},
\[
E(u_\varepsilon)=\frac{t^2}{2}\,\varepsilon^{-2}\,\|\nabla Q\|_{L^2(\RN)}^2+O(1)
-\frac{t^p}{p}\,\varepsilon^{-\frac{N(p-2)}{2}}\Big(\|Q\|_{L^p(\RN)}^p+O(\varepsilon^2)\Big).
\]
Since $\tfrac{N(p-2)}{2}>2$ and $t>0$, $E(u_\varepsilon)\to-\infty$ as $\varepsilon\to0^+$. Hence $m(a)=-\infty$ for every $a>0$.
\end{proof}

\subsection{Existence of minimizers}\label{sec:C}

The infimum is attained as soon as it lies below $\tfrac12\La a^2$, in the two regimes where $E$ is coercive.
\begin{proposition}\label{thm:C}
Let $N\ge3$, and assume either $2<p<\bar p$, or $p=\bar p$ and $a<\|Q\|_{L^2(\RN)}$. If $m(a)<\tfrac12\La a^2$, then $m(a)$ is attained by a positive, radially symmetric-decreasing $u_a\in S(a)$, which solves \eqref{eq:P} with a multiplier $\mu_a<\La$ and coincides with $U_{\mu_a}$ up to a hyperbolic isometry.
\end{proposition}

\begin{corollary}\label{cor:dich}
Let $N\ge3$ and $p=\bar p$, let $a_1$ be the constant of Theorem~\ref{thm:A}(i), and set
\[
a_c:=\inf\big\{a>0:\ m(a)<\tfrac12\La a^2\big\},\qquad C_*:=\sup_{u\neq0}\frac{\|u\|_p^p}{\|u\|_2^{4/N}\,\normL{u}^2} ,
\]
where the supremum is taken over $u\in H^1(\BN)$. Then $a_c=\big(\frac{p}{2C_*}\big)^{N/4}\in\big[a_1,\|Q\|_{L^2(\RN)}\big]$, $m(a)=\tfrac12\La a^2$ for $0<a\le a_c$, $m(a)<\tfrac12\La a^2$ for $a>a_c$, and $m(a)$ is not attained for $0<a<a_c$. Exactly one of the following holds.
\begin{enumerate}[(a)]
\item $a_c=\|Q\|_{L^2(\RN)}$. This case occurs if and only if \eqref{eq:PGN} holds, in particular, if $M(\lambda)\ge\|Q\|_{L^2(\RN)}^2$ for every $\lambda<\La$. In this case, $m(\|Q\|_{L^2(\RN)})$ is attained if and only if equality holds in \eqref{eq:PGN} for some $u\neq0$, and then it is attained by a positive solution of \eqref{eq:P}--\eqref{eq:mass}, which coincides with $U_\mu$ up to an isometry for some $\mu<\La$ with $M(\mu)=\|Q\|_{L^2(\RN)}^2$.
\item $a_c<\|Q\|_{L^2(\RN)}$. Then $C_*$ is attained, and for every $a\in[a_c,\|Q\|_{L^2(\RN)})$ the infimum $m(a)$ is attained by a positive solution of \eqref{eq:P}--\eqref{eq:mass}, which coincides with $U_{\mu_a}$ up to an isometry for some $\mu_a<\La$.
\end{enumerate}
\end{corollary}

Under the assumptions of Proposition~\ref{thm:C}, $E$ is coercive on $S(a)$, by Proposition~\ref{thm:B}(i) if $p<\bar p$ and by \eqref{eq:coercive} if $p=\bar p$, and $\mt(a)\in(-\infty,0)$. The key tool for excluding loss of mass is the following scaling inequality, which holds for every $p>2$ (see also \cite[Lemma~4.5]{AS}).

\begin{lemma}\label{lem:mono}
If $0<b<a$ and $\mt(b)<0$, then $\mt(a)\le\big(\tfrac ab\big)^2\mt(b)<\mt(b)$.
\end{lemma}

\begin{proof}
Let $\tau:=\tfrac ab>1$ and let $(v_n)\subset S(b)$ with $\Et(v_n)\to\mt(b)$. Then $\tau v_n\in S(a)$ and, since $p>2$,
\[
\mt(a)\ \le\ \Et(\tau v_n)=\frac{\tau^2}{2}\normL{v_n}^2-\frac{\tau^p}{p}\|v_n\|_p^p
= \tau^2\,\Et(v_n)-\frac{\tau^p-\tau^2}{p}\,\|v_n\|_p^p\ \le\ \tau^2\,\Et(v_n).
\]
Letting $n\to\infty$ gives $\mt(a)\le \tau^2\mt(b)$, and $\tau^2\mt(b)<\mt(b)$ because $\mt(b)<0$ and $\tau^2>1$. 
\end{proof}
\begin{lemma}\label{lem:minsol}
Let $N\ge3$, $2<p<2^*$ and $a>0$, and let $u$ be a global minimizer of $E$ on $S(a)$. Then $u$ is a weak solution of \eqref{eq:P} with $\mu=\big(\|\nabla_{\BN}u\|_2^2-\|u\|_p^p\big)/a^2$. If, in addition, $u\ge0$, then $\mu<\La$ and $u=U_\mu\circ T$ for an isometry $T$ of $\BN$. In particular, $a\in\Ad$.
\end{lemma}

\begin{proof}
Since $p<2^*$, $E\in C^1(H^1(\BN))$, and $S(a)$ is a $C^1$-submanifold of $H^1(\BN)$ of codimension one. By the Lagrange multiplier rule, there is $\mu\in\R$ with $E'(u)\varphi=\mu\int_{\BN}u\varphi\dV$ for every $\varphi\in H^1(\BN)$, and $\varphi=u$ gives the value of $\mu$. Now let $u\ge0$. As in the proof of Lemma~\ref{lem:Sattained}, $u\in C^2(\BN)$ and $u>0$. Theorem~\ref{thm:MS}(a) excludes $\mu>\La$, and also $\mu=\La$ because $u\in H^1(\BN)$. Theorem~\ref{thm:MS}(c) gives the isometry $T$.
\end{proof}

\begin{proof}[Proof of Proposition \ref{thm:C}] Let $(u_n)\subset S(a)$ with $E(u_n)\to m(a)$. By Lemma~\ref{lem:symm}, replacing $u_n$ by its hyperbolic symmetrization $u_n^*$ preserves $\|u_n\|_2$ and $\|u_n\|_p$ and does not increase $\|\nabla_{\BN}u_n\|_2$. Hence we may assume that each $u_n$ is nonnegative, radial and nonincreasing in $r$. By coercivity, the sequence $(u_n)$ is bounded in $H^1(\BN)$. By Lemma~\ref{lem:compact}, up to a subsequence, $u_n\rightharpoonup u$ weakly in $H^1(\BN)$, $u_n\to u$ in $L^p(\BN)$ and $u_n\to u$ a.e., for some $u\in H^1_{\mathrm{rad}}(\BN)$. In particular, $u\ge0$, and by Lemma~\ref{lem:helly} we may take $u$ nonincreasing in $r$.

\smallskip
\noindent
However, if $u=0$, then $\|u_n\|_p\to0$, and therefore
\[
\mt(a)=\lim_{n\to\infty}\Et(u_n)=\lim_{n\to\infty}\Big(\tfrac12\normL{u_n}^2-\tfrac1p\|u_n\|_p^p\Big)\ \ge\ 0,
\]
which contradicts $\mt(a)<0$. Hence $u\neq0$, and $b:=\|u\|_2\in(0,a]$ by weak lower semicontinuity.

\smallskip
\noindent
Write $w_n:=u_n-u$, so that $w_n\rightharpoonup0$ weakly in $H^1(\BN)$. By weak convergence,
\[
\|\nabla_{\BN}u_n\|_2^2=\|\nabla_{\BN}u\|_2^2+\|\nabla_{\BN}w_n\|_2^2+o(1),\qquad
a^2=\|u\|_2^2+\|w_n\|_2^2+o(1),
\]
while $\|u_n\|_p^p\to\|u\|_p^p$. Hence $\normL{u_n}^2=\normL{u}^2+\normL{w_n}^2+o(1)$, the limit of $\normL{w_n}^2$ exists, and
\begin{equation}\label{eq:split}
\mt(a)=\lim_{n\to\infty}\Et(u_n)=\Et(u)+\tfrac12\lim_{n\to\infty}\normL{w_n}^2\ \ge\ \Et(u)\ \ge\ \mt(b),
\end{equation}
where we used $\normL{w_n}^2\ge0$, which holds by \eqref{eq:poincare}, and $u\in S(b)$.

\smallskip
\noindent
Suppose that $b<a$. If $\mt(b)<0$, then $\mt(a)<\mt(b)$ by Lemma~\ref{lem:mono}, which contradicts \eqref{eq:split}. If $\mt(b)\ge0$, then $\mt(a)\ge0$ by \eqref{eq:split}, which contradicts $\mt(a)<0$. Hence $b=a$, i.e., $u\in S(a)$. Then \eqref{eq:split} gives $\mt(a)\ge\Et(u)\ge\mt(a)$, so $u$ is a minimizer, $\Et(u)=\mt(a)$, and $\normL{w_n}\to0$.

\smallskip
\noindent
Since $u\ge0$ and $u$ is radial and nonincreasing in $r$, Lemma~\ref{lem:minsol} completes the proof.
\end{proof}
\noindent
The threshold $a_c$ is given by a best constant. We prove this together with the mass-subcritical case, which is used in Section~\ref{sec:masses}.

\begin{lemma}\label{lem:Kp}
Let $N\ge3$ and $2<p\le\bar p$. Set
\begin{equation}\label{eq:Kp}
K_p:=\sup_{u\neq0}\mathcal K(u),\qquad \mathcal K(u):=\frac{\|u\|_p^p}{\|u\|_2^{p-2}\,\normL{u}^2},\qquad a_0:=\Big(\frac{p}{2K_p}\Big)^{\frac1{p-2}},
\end{equation}
where the supremum is taken over $u\in H^1(\BN)$.
\begin{enumerate}[(i)]
\item $0<K_p<\infty$.
\item $m(a)=\tfrac12\La a^2$ for $0<a\le a_0$, $m(a)<\tfrac12\La a^2$ for $a>a_0$, and $m(a)$ is not attained for $0<a<a_0$.
\item $m(a_0)$ is attained if and only if $K_p$ is attained. In that case, $m(a_0)$ is attained by a positive solution of \eqref{eq:P}--\eqref{eq:mass}, which coincides with $U_\mu$ up to an isometry for some $\mu<\La$.
\item $K_p$ is attained if $p<\bar p$, and also if $p=\bar p$ and $K_{\bar p}>\frac p2\|Q\|_{L^2(\RN)}^{-4/N}$.
\end{enumerate}
\end{lemma}

\begin{proof}
(i) Let $u\neq0$ and $t:=\normL{u}/\|u\|_2$, which is positive by \eqref{eq:ps}. By \eqref{eq:gn2} and by \eqref{eq:ps} with $q=p$,
\begin{equation}\label{eq:Kbound}
\mathcal K(u)\le S_N^{-\theta p/2}\,t^{\theta p-2},\qquad \mathcal K(u)\le S_{N,p}^{-p/2}\,t^{p-2} .
\end{equation}
Since $\theta p\le2<p$, the minimum of the two right-hand sides is bounded on $(0,\infty)$, so $K_p<\infty$.

(ii) For $u\in S(a)$ we have $\Et(u)=\frac12\normL{u}^2\big(1-\frac2p\,\mathcal K(u)\,a^{p-2}\big)$. If $a\le a_0$, then $\Et\ge0$ on $S(a)$, and $\mt(a)=0$ by Proposition~\ref{prop:upper}. If $a>a_0$, there is $v\neq0$ with $\frac2p\mathcal K(v)a^{p-2}>1$, and $u:=av/\|v\|_2\in S(a)$ satisfies $\Et(u)<0$ because $\mathcal K(u)=\mathcal K(v)$. If $a<a_0$ and $u\in S(a)$ satisfies $\Et(u)=0$, then $\Et(tu)=t^2\Et(u)-\frac{t^p-t^2}{p}\|u\|_p^p<0$ for every $t>1$, which contradicts $\mt(ta)=0$ for $t\in(1,a_0/a)$.

(iii) Let $v$ be a maximizer. Then $|v|$ is also a maximizer, since $\normL{|v|}\le\normL{v}$. The function $u:=a_0|v|/\|v\|_2\in S(a_0)$ satisfies $\Et(u)=\frac12\normL{u}^2\big(1-\frac2pK_pa_0^{p-2}\big)=0=\mt(a_0)$. Hence $u\ge0$ is a global minimizer of $E$ on $S(a_0)$, and Lemma~\ref{lem:minsol} applies. Conversely, let $u$ be a global minimizer of $E$ on $S(a_0)$. Then $\Et(u)=\mt(a_0)=0$ by (ii), and $\normL{u}>0$ by \eqref{eq:ps}. Hence $\frac2p\mathcal K(u)a_0^{p-2}=1$, that is, $\mathcal K(u)=\frac p2a_0^{2-p}=K_p$, and $u$ is a maximizer.

(iv) Let $(u_n)$ be a maximizing sequence. By Lemma~\ref{lem:symm}, $\mathcal K(u_n^*)\ge\mathcal K(u_n)$, and $\mathcal K(cu)=\mathcal K(u)$ for $c\neq0$. So we may assume that $u_n=u_n^*$ and $\|u_n\|_2=1$. Let $t_n:=\normL{u_n}$. By the second bound in \eqref{eq:Kbound}, $(t_n)$ is bounded away from $0$. If $p<\bar p$, then $\theta p<2$, and the first bound shows that $(t_n)$ is bounded. If $p=\bar p$, then \eqref{eq:gnsharp} and $\|\nabla_{\BN}u_n\|_2^2=t_n^2+\La$ give $\mathcal K(u_n)\le\frac p2\|Q\|_{L^2(\RN)}^{-4/N}\big(1+\La t_n^{-2}\big)$, so $(t_n)$ is bounded because $K_{\bar p}>\frac p2\|Q\|_{L^2(\RN)}^{-4/N}$. Hence $(u_n)$ is bounded in $H^1(\BN)$. By Lemma~\ref{lem:compact}, a subsequence satisfies $u_n\rightharpoonup u$ weakly in $H^1(\BN)$, $u_n\to u$ in $L^p(\BN)$ and $t_n\to t\in(0,\infty)$. Then $\|u\|_p^p=\lim_n\mathcal K(u_n)\,t_n^2=K_pt^2>0$. Moreover, $\|u\|_2\le1$ and $\normL{u}\le t$ by weak lower semicontinuity, since $\normL{\cdot}^2$ is convex and continuous on $H^1(\BN)$ by \eqref{eq:poincare}. Hence $\mathcal K(u)\ge K_p$.
\end{proof}

\begin{proof}[Proof of Corollary~\ref{cor:dich}]
We have $C_*=K_{\bar p}$, and $m(a)<\tfrac12\La a^2$ if and only if $\mt(a)<0$. Lemma~\ref{lem:Kp}(ii) gives $a_c=a_0=\big(\frac{p}{2C_*}\big)^{N/4}$ and the statements for $a\neq a_c$, and $a_1\le a_c\le\|Q\|_{L^2(\RN)}$ by Theorem~\ref{thm:A}(i) and (iii). Since $a_c\le\|Q\|_{L^2(\RN)}$ means $C_*\ge\frac p2\|Q\|_{L^2(\RN)}^{-4/N}$, we have $a_c=\|Q\|_{L^2(\RN)}$ if and only if $C_*\le\frac p2\|Q\|_{L^2(\RN)}^{-4/N}$, which is \eqref{eq:PGN}. In case (a), $a_0=\|Q\|_{L^2(\RN)}$ and $C_*=\frac p2\|Q\|_{L^2(\RN)}^{-4/N}$, so $C_*$ is attained if and only if equality holds in \eqref{eq:PGN} for some $u\neq0$, and Lemma~\ref{lem:Kp}(iii) gives the statement on $m(\|Q\|_{L^2(\RN)})$. In case (b), $C_*>\frac p2\|Q\|_{L^2(\RN)}^{-4/N}$, so $C_*$ and $m(a_c)$ are attained by Lemma~\ref{lem:Kp}(iii) and (iv), and Proposition~\ref{thm:C} applies to every $a\in(a_c,\|Q\|_{L^2(\RN)})$. The minimizer $U_{\mu_a}$ then has $M(\mu_a)=a^2<\|Q\|_{L^2(\RN)}^2$, so case (b) is excluded if $M\ge\|Q\|_{L^2(\RN)}^2$ on $(-\infty,\La)$.
\end{proof}

\section{Proof of Theorem \ref{thm:branch}}\label{sec:thm1}

\subsection{Proof of Theorem \ref{thm:branch}(ii)}\label{sec:D}

Throughout this subsection $2<p<2^*$, $\alpha:=\tfrac1{p-2}$ and $\omega:=-\lambda$, and we let $\omega\to+\infty$. We write $U:=U_{-\omega}$ for the unique positive solution in $H^1(\BN)$ of \eqref{eq:uncon} that is radial and decreasing about the origin (Theorem~\ref{thm:MS}), and we regard $U$ as a function of $r=d(x,0)$. Then
\begin{equation}\label{eq:Ueq}
-U''-(N-1)\coth(r)\,U'+\omega U=U^{p-1}\quad\text{for }r>0,\qquad U'(0)=0,\qquad U>0 .
\end{equation}
This is \cite[(3.4)]{MS}. Since $U\in C^2(\BN)$ is radial, its profile satisfies $U\in C^2(0,\infty)\cap C^1[0,\infty)$ with $U'(0)=0$. Since $U\in H^1(\BN)$, the assumption (3.2) of \cite[Lemma~3.2]{MS} holds, and this lemma gives $U'<0$ on $(0,\infty)$ and $U(r),U'(r)\to0$ as $r\to\infty$.

At scale $1/\sqrt\omega$ the hyperbolic metric is flat up to an error of order $\omega^{-1}$, so the rescaled profile solves a perturbation of \eqref{eq:Qeq}.

\begin{lemma}\label{lem:rescale}
Define the radial profile
\[
v=v_\omega \,,\quad v(s):=\omega^{-\alpha}\,U\big(s/\sqrt\omega\big)\quad\text{for }s\ge0 .
\]
Then $v$ is positive and decreasing, $v(s)\to0$ and $v'(s)\to0$ as $s\to\infty$, and
\begin{equation}\label{eq:veq}
-v''-\frac{N-1}{s}\,h\Big(\frac{s}{\sqrt\omega}\Big)\,v'+v=v^{p-1}\quad\text{for }s>0,\quad v'(0)=0,
\end{equation}
where $h(x):=x\coth x$ satisfies $h\ge1$ on $(0,\infty)$ and $h(x)=1+O(x^2)$ as $x\to0$.
\end{lemma}

\begin{proof}
Since $v'(s)=\omega^{-\alpha-1/2}\,U'(s/\sqrt\omega)$, the properties of $v$ follow from those of $U$ stated after \eqref{eq:Ueq}. We substitute $U(r)=\omega^{\alpha}v(\sqrt\omega\,r)$ into \eqref{eq:Ueq}. The linear terms produce the common factor $\omega^{\alpha+1}$, while the nonlinearity produces $\omega^{\alpha(p-1)}$. Since $\alpha(p-1)=\alpha+1$, the two coincide, and \eqref{eq:veq} follows, with $(N-1)\coth(s/\sqrt\omega)\cdot\omega^{-1/2}=\tfrac{N-1}{s}h(s/\sqrt\omega)$. Finally,  $x\coth x=1+\tfrac{x^2}{3}+O(x^4)$ as $x\to0$ and $x\coth x\ge1$ for $x>0$. 
\end{proof}
\begin{lemma}\label{lem:ham}
Let $v=v_\omega$ and
\[
H(s):=\tfrac12 v'(s)^2-\tfrac12 v(s)^2+\tfrac1p v(s)^p\quad\text{for }s\ge0 .
\]
Then $H$ is nonincreasing on $[0,\infty)$ and $\lim_{s\to\infty}H(s)=0$. Hence $H\ge0$, and in particular,
\begin{equation}\label{eq:lowerv0}
v_\omega(0)\ \ge\ \Big(\tfrac p2\Big)^{\frac1{p-2}}\ >\ 1
\quad\text{for every }\omega>0 .
\end{equation}
\end{lemma}

\begin{proof}
By \eqref{eq:veq}, for $s>0$,
\[
H'(s)=v'\big(v''-v+v^{p-1}\big)=-\frac{N-1}{s}\,h\Big(\frac{s}{\sqrt\omega}\Big)\,v'(s)^2\ \le\ 0 .
\]
The limit $H_\infty:=\lim_{s\to\infty}H(s)$ exists, because $H$ is nonincreasing and $H\ge-\tfrac12v(0)^2$. Since $v(s)\to0$ and $v'(s)\to0$ as $s\to\infty$ by Lemma~\ref{lem:rescale}, $H_\infty=0$. Hence $H\ge0$ on $(0,\infty)$, and letting $s\to0^+$ with $v'(0)=0$, we obtain $H(0^+)=-\tfrac12v(0)^2+\tfrac1pv(0)^p\ge0$, which is \eqref{eq:lowerv0}.
\end{proof}

\begin{lemma}[Uniform upper bound]\label{lem:sup}
$\displaystyle\sup_{\omega\ge1}v_\omega(0)<\infty$.
\end{lemma}
\begin{proof}
Let $A_\omega:=v_\omega(0)=\sup v_\omega$. Suppose, for contradiction, that $A_{\omega_j}\to\infty$ for some sequence $\omega_j\ge1$. Set $\varsigma_j:=A_{\omega_j}^{-(p-2)/2}$, so that $\varsigma_j\to0$, and
\[
z_j(\tau):=A_{\omega_j}^{-1}\,v_{\omega_j}(\varsigma_j\tau),\qquad\text{so that}\qquad 0\le z_j\le z_j(0)=1 .
\]

From \eqref{eq:veq},
\[
-z_j''-\frac{N-1}{\tau}\,h\Big(\frac{\varsigma_j\tau}{\sqrt{\omega_j}}\Big)\,z_j'+A_{\omega_j}^{-(p-2)}z_j=z_j^{p-1}.
\]
 As a radial function of $y\in\RN$, $z_j$ therefore solves
\[
-\Delta z_j-b_j\cdot\nabla z_j+A_{\omega_j}^{-(p-2)}z_j=z_j^{p-1},\qquad b_j(y):=(N-1)\left(h\left(\frac{\varsigma_j|y|}{\sqrt{\omega_j}}\right)-1\right)\frac{y}{|y|^2} .
\]
Since $h(x)-1=O(x^2)$, we have $|b_j(y)|\le C\varsigma_j^2|y|$ on bounded sets, so $b_j\to0$ locally uniformly. The right-hand side is bounded by $1$, and $b_j$ is smooth because $h$ is even and analytic. Interior $W^{2,q}$ estimates and then Schauder estimates bound $(z_j)$ in $C^{2,\vartheta}_{\mathrm{loc}}(\RN)$ for some $\vartheta\in(0,1)$, and a diagonal argument yields a subsequence with $z_j\to z$ in $C^2_{\mathrm{loc}}(\RN)$, where $z$ is a classical solution of
\[
-\Delta z=z^{p-1}\ \text{in }\RN,\qquad 0\le z\le1,\qquad z(0)=1 .
\]
Since $2<p<2^*$, the Liouville theorem of Gidas and Spruck \cite{GiSp} forces $z\equiv0$, which contradicts $z(0)=1$.
\end{proof}

\begin{lemma}\label{lem:limit}
$v_\omega\to Q$ in $C^1_{\mathrm{loc}}([0,\infty))$ as $\omega\to\infty$.
\end{lemma}

\begin{proof}
By Lemmas~\ref{lem:ham} and~\ref{lem:sup}, $(\tfrac p2)^{1/(p-2)}\le v_\omega(0)\le C$ for $\omega\ge1$. Let $\omega_j\to\infty$. Since $h(s/\sqrt{\omega_j})\to1$ locally uniformly, the elliptic estimates of the proof of Lemma~\ref{lem:sup} give a subsequence with $v_{\omega_j}\to v$ in $C^1_{\mathrm{loc}}([0,\infty))$, where $v$ is nonnegative, nonincreasing and bounded, and solves
\begin{equation}\label{eq:vlim}
-v''-\frac{N-1}{s}v'+v=v^{p-1}\quad\text{for }s>0,\qquad v'(0)=0,\qquad v(0)\ge\Big(\tfrac p2\Big)^{\frac1{p-2}}>1 
\end{equation}
in the classical sense.

 \smallskip
 Since $v$ is nonincreasing and bounded below by $0$, the limit $v_\infty:=\lim_{s\to\infty}v(s)\ge0$ exists. Integrating \eqref{eq:vlim} in the form $(s^{N-1}v')'=s^{N-1}(v-v^{p-1})$ from $0$ to $s$ gives
\[
s^{N-1}v'(s)=\int_0^s t^{N-1}\big(v(t)-v(t)^{p-1}\big)\,dt .
\]
If $c:=v_\infty-v_\infty^{p-1}\neq0$, the right-hand side is $\frac cN s^N(1+o(1))$ as $s\to\infty$, so $v'(s)=\frac cN s(1+o(1))$, and $v$ is unbounded, a contradiction. Hence $v_\infty=v_\infty^{p-1}$, that is, $v_\infty\in\{0,1\}$.

\smallskip
\emph{Exclusion of $v_\infty=1$.} Let $H:=\tfrac12v'^2-\tfrac12v^2+\tfrac1pv^p$. By Lemma~\ref{lem:ham}, $H_{\omega_j}\ge0$, and $H_{\omega_j}\to H$ locally uniformly, so $H\ge0$ on $[0,\infty)$. As in the proof of Lemma~\ref{lem:ham}, with $h\equiv1$, $H$ is nonincreasing, so $H(s)$ and hence $v'(s)^2$ converge as $s\to\infty$. Since $\int_1^\infty|v'|\,ds=v(1)-v_\infty<\infty$, we get $v'(s)\to0$. If $v_\infty=1$, then $H(s)\to\frac1p-\frac12<0$, which is impossible. Hence $v_\infty=0$.

\smallskip
\emph{Conclusion.} The function $v$ is positive on $[0,\infty)$. Indeed, $v(0)>1$, and if $v(s_1)=0$ for some $s_1>0$, then $v'(s_1)=0$, and uniqueness for the initial value problem with data at $s_1$ gives $v\equiv0$ on $(0,\infty)$, which contradicts $v(0)>1$. Thus $v$ is a positive solution of \eqref{eq:vlim} with $v(s)\to0$ as $s\to\infty$. This is the boundary value problem of \cite{Kw}, which has exactly one solution. By the proof of Lemma~\ref{lem:Q}, the profile of $Q$ solves the same problem, so $v=Q$. Since every sequence $\omega_j\to\infty$ has a subsequence along which $v_{\omega_j}\to Q$ in $C^1_{\mathrm{loc}}([0,\infty))$, we conclude that $v_\omega\to Q$ in $C^1_{\mathrm{loc}}([0,\infty))$ as $\omega\to\infty$.
\end{proof}
The next lemma controls the tails of $U$ uniformly in $\omega$, by comparison with an explicit supersolution.
\begin{lemma}\label{lem:tails}
There are $R_N>0$ and $\omega_0\ge16(N-1)^2$, depending only on $N$ and $p$, with the following properties. Let $\eta:=2Q(R_N)$, and for $\omega\ge\omega_0$ let $d_0:=R_N/\sqrt\omega$. Then, for every $\omega\ge\omega_0$:
\begin{enumerate}[(a)]
\item $\eta^{p-2}\le\tfrac12$, and $v_\omega(s)\le\eta$ for every $s\ge R_N$.
\item $U\le W$ on $\{d\ge d_0\}$, where $d=d(x,0)$ and $W(d):=\eta\,\omega^{\alpha}e^{R_N/2}e^{-\sqrt\omega\,d/2}$.
\item $v_\omega(s)\le Ce^{-s/2}$ for every $s\ge0$.
\end{enumerate}
\end{lemma}

\begin{proof}
(a) Since $Q(R)\to0$ as $R\to\infty$, we can choose $R_N$ with $(2Q(R_N))^{p-2}\le\tfrac12$. By Lemma~\ref{lem:limit}, $v_\omega(R_N)\to Q(R_N)<\eta$, so $v_\omega(R_N)\le\eta$ for $\omega$ large. Since $v_\omega$ is decreasing, $v_\omega(s)\le\eta$ for every $s\ge R_N$.

\smallskip
(b) On $\{d\ge d_0\}$, we have $\sqrt\omega\,d\ge R_N$, so by (a) and $\alpha(p-2)=1$,
\[
U^{p-2}=\omega\,v_\omega(\sqrt\omega\,d)^{p-2}\le\omega\,\eta^{p-2}\le\tfrac\omega2 .
\]
Hence by \eqref{eq:Ueq},
\[
-\Delta_{\BN}U+\tfrac\omega2U\ \le\ -\Delta_{\BN}U+\omega U-U^{p-1}=0 .
\]
For the radial function $W$, with $\varrho:=\tfrac{\sqrt\omega}{2}$, we have $W'=-\varrho W$ and $W''=\varrho^2W$, so
\[
-\Delta_{\BN}W+\tfrac\omega2W=\Big(\tfrac\omega4+\varrho(N-1)\coth d\Big)W\ \ge\ 0 .
\]
On $\{d=d_0\}$, $W(d_0)=\eta\,\omega^{\alpha}\ge\omega^{\alpha}v_\omega(R_N)=U(d_0)$ by (a). Both $U$ and $W$ belong to $H^1(\{d>d_0\})$, the second because $|\nabla_{\BN}W|=\frac{\sqrt\omega}{2}W$ and $\sqrt\omega>2(N-1)$. Hence $\phi:=(U-W)^+\in H^1_0(\{d>d_0\})$. Testing the two inequalities with $\phi$ and subtracting, we obtain
\[
\int_{\{d>d_0\}}|\nabla_{\BN}\phi|^2\dV+\frac\omega2\int_{\{d>d_0\}}\phi^2\dV\ \le\ 0 ,
\]
so $\phi\equiv0$, i.e., $U\le W$ on $\{d\ge d_0\}$.

\smallskip
(c) For $s\ge R_N$, (b) gives $v_\omega(s)=\omega^{-\alpha}U(s/\sqrt\omega)\le\omega^{-\alpha}W(s/\sqrt\omega)=\eta\,e^{R_N/2}e^{-s/2}$, and $v_\omega\le C$ on $[0,R_N]$ by Lemma~\ref{lem:sup}.
\end{proof}

\begin{proof}[Proof of Theorem \ref{thm:branch}(ii)]
Let $V_\omega(s):=\big(\frac{\sinh(s/\sqrt\omega)}{s/\sqrt\omega}\big)^{N-1}$. Since $\dV=\sinh^{N-1}r\,dr\,d\sigma$ and $U(r)=\omega^{\alpha}v_\omega(\sqrt\omega\,r)$, the substitution $r=s/\sqrt\omega$ gives
\begin{equation}\label{eq:MPexact}
\omega^{\frac N2-2\alpha}M(-\omega)=\sigma_{N-1}\int_0^\infty v_\omega^2\,V_\omega\,s^{N-1}\,ds,\qquad
\omega^{\frac N2-p\alpha}P(-\omega)=\sigma_{N-1}\int_0^\infty v_\omega^p\,V_\omega\,s^{N-1}\,ds .
\end{equation}
We have $V_\omega\to1$ pointwise, and $V_\omega(s)\le e^{(N-1)s/\sqrt\omega}\le e^{s/4}$ for $\omega\ge\omega_0$, because $\frac{\sinh x}{x}\le e^x$. By Lemma~\ref{lem:tails}(c), both integrands in \eqref{eq:MPexact} are bounded by $C s^{N-1}e^{-3s/4}$ for $\omega\ge\omega_0$, and they converge pointwise to $Q^2s^{N-1}$ and $Q^ps^{N-1}$ by Lemma~\ref{lem:limit}. Dominated convergence gives the two limits. The trichotomy follows from the sign of $\tfrac N2-2\alpha=\tfrac{N(p-2)-4}{2(p-2)}$.
\end{proof}

\subsection{Proof of Theorem \ref{thm:branch}(i)}\label{sec:edge}

\begin{proof}[Proof of Theorem \ref{thm:branch}(i)]
Let $u\in H^1(\BN)$ be a positive solution of \eqref{eq:P} with a multiplier $\mu$. As in the proof of Lemma~\ref{lem:Sattained}, elliptic regularity gives $u\in C^2(\BN)$. Thus $u$ is a positive solution of \eqref{eq:uncon} with $\lambda=\mu$. If $\mu>\La$, this contradicts the first part of Theorem~\ref{thm:MS}(a). If $\mu=\La$, it contradicts the second part, since $u\in H^1(\BN)$. Hence $\mu<\La$. By Theorem~\ref{thm:MS}(b) and (c), $u=U_\mu\circ T$ for some isometry $T$ of $\BN$, and therefore $\|u\|_2^2=\|U_\mu\|_2^2=M(\mu)$. Conversely, for every $\lambda<\La$, the function $U_\lambda$ is a positive solution of \eqref{eq:P}--\eqref{eq:mass} with $\mu=\lambda$ and $a=M(\lambda)^{1/2}$. Hence the set of admissible masses is exactly $\{M(\lambda)^{1/2}:\ \lambda<\La\}$.
\end{proof}

\subsection{A compactness lemma along the branch}\label{sec:compact}
The remainder of this section relies on the following lemma. 
\begin{lemma}\label{lem:branchcompact}
Let $\lambda_j<\La$ with $\lambda_j\to\bar\lambda\in(-\infty,\La]$, write $U_j:=U_{\lambda_j}$, and assume that
\[
\sup_j\ \|U_j\|_{H^1(\BN)}\ <\ \infty .
\]
Then, up to a subsequence, $U_j\rightharpoonup U$ weakly in $H^1(\BN)$, $U_j\to U$ in $L^p(\BN)$ and $U_j\to U$ a.e., where $U\in H^1(\BN)$ is a positive solution of \eqref{eq:uncon} with $\lambda=\bar\lambda$, radial and nonincreasing in $r$, and
\begin{equation}\label{eq:limitlower}
\|U\|_p^{p-2}\ =\ \lim_{j\to\infty} S_{\lambda_j}\ \ge\ S_\La\ >\ 0 .
\end{equation}
\end{lemma}

\begin{proof}
Each $U_j$ is positive, radial and decreasing in $r$. By the boundedness in $H^1(\BN)$ and Lemma~\ref{lem:compact}, there is a subsequence, not relabeled, and $U\in H^1_{\mathrm{rad}}(\BN)$ such that $U_j\rightharpoonup U$ weakly in $H^1(\BN)$, $U_j\to U$ in $L^p(\BN)$ and $U_j\to U$ a.e. In particular, $U\ge0$, and by Lemma~\ref{lem:helly} we may take $U$ radial and nonincreasing in $r$.

\smallskip
Also, $U$ is nontrivial. By Lemma~\ref{lem:Sattained}, $\|U_j\|_p^{p-2}=S_{\lambda_j}$ for every $j$. By Lemma~\ref{lem:Sprop} and \eqref{eq:Slower}, the sequence $(S_{\lambda_j})$ satisfies $S_\La\le S_{\lambda_j}\le S_{\inf_k\lambda_k}$, so after passing to a further subsequence it converges, and its limit is at least $S_\La>0$. Moreover, $\|U_j\|_p\to\|U\|_p$ because $U_j\to U$ in $L^p(\BN)$. This proves \eqref{eq:limitlower}. In particular, $\|U\|_p>0$, and hence $U\neq0$.

\smallskip
We can pass to the limit in the weak form of the equation of $U_j$, using weak convergence in $H^1(\BN)$ for the linear terms and $U_j^{p-1}\to U^{p-1}$ in $L^{p/(p-1)}(\BN)$ for the nonlinear term. Hence $U$ is a weak solution in $H^1(\BN)$ of \eqref{eq:uncon} with $\lambda=\bar\lambda$, i.e.,
\[
\int_{\BN}\big(\nabla_{\BN}U\cdot\nabla_{\BN}\varphi-\bar\lambda\,U\varphi\big)\dV=\int_{\BN}U^{p-1}\varphi\dV\quad\text{for every }\varphi\in C_c^\infty(\BN),
\]
and by density this identity holds for every $\varphi\in H^1(\BN)$.

\smallskip
Moreover, by Steps~1--3, $U\ge0$ is a nontrivial weak solution in $H^1(\BN)$ of \eqref{eq:uncon} with $\lambda=\bar\lambda$. As in the proof of Lemma~\ref{lem:Sattained}, elliptic regularity and the strong maximum principle give $U\in C^2(\BN)$ and $U>0$ on $\BN$.
\end{proof}

\subsection{Proof of Theorem \ref{thm:branch}(iv)}\label{sec:blowupEdge}

\begin{proof}[Proof of Theorem \ref{thm:branch}(iv)]
Suppose, for contradiction, that $M(\lambda)\not\to+\infty$ as $\lambda\to\La^-$. Then there are $\lambda_j\uparrow\La$ with $\overline M:=\sup_jM(\lambda_j)<\infty$. Discarding finitely many terms, we may assume $\lambda_j\ge0$. By Lemma~\ref{lem:Sattained} and the monotonicity of $\lambda\mapsto S_\lambda$,
\[
\normlam{U_j}{\lambda_j}^2=S_{\lambda_j}^{\frac{p}{p-2}}\le S_{0}^{\frac{p}{p-2}},
\]
and therefore
\[
\|\nabla_{\BN}U_j\|_2^2=\normlam{U_j}{\lambda_j}^2+\lambda_j\,M(\lambda_j)\ \le\ S_0^{\frac{p}{p-2}}+\La\overline M,
\qquad
\|U_j\|_2^2=M(\lambda_j)\le\overline M .
\]
Thus $(U_j)$ is bounded in $H^1(\BN)$, and Lemma~\ref{lem:branchcompact} with $\bar\lambda=\La$ gives a positive solution $U\in H^1(\BN)$ of
\[
-\Delta_{\BN}U=\La\,U+U^{p-1}\qquad\text{in }\BN .
\]
This contradicts the second part of Theorem~\ref{thm:MS}(a). Hence $M(\lambda)\to+\infty$ as $\lambda\to\La^-$.
\end{proof}

\subsection{Proof of Theorem \ref{thm:branch}(iii)}\label{sec:cont}

\begin{proof}[Proof of Theorem \ref{thm:branch}(iii)]
The continuity of $P$ is immediate, since $P(\lambda)=S_\lambda^{p/(p-2)}$ by \eqref{eq:branchid} and $\lambda\mapsto S_\lambda$ is continuous on $(-\infty,\La)$ by Lemma~\ref{lem:Sprop}.

For $M$, fix $\bar\lambda\in(-\infty,\La)$ and let $\lambda_j\to\bar\lambda$. It suffices to show that every subsequence of $(\lambda_j)$ has a further subsequence along which $M(\lambda_j)\to M(\bar\lambda)$.

Write $U_j:=U_{\lambda_j}$. We first show that $(U_j)$ is bounded in $H^1(\BN)$. Choose $\tilde\lambda\in(\bar\lambda,\La)$ with $\tilde\lambda\ge0$, and set $\lambda_{\min}:=\inf_j\lambda_j>-\infty$. Discarding finitely many terms, we may assume that $\lambda_j\le\tilde\lambda$ for all $j$. By Lemma~\ref{lem:equiv} with $\tilde\lambda$ in place of $\bar\lambda$, by \eqref{eq:branchid} and by the monotonicity of $\lambda\mapsto S_\lambda$,
\[
c(\tilde\lambda)\,\|U_j\|_{H^1}^2\ \le\ \normlam{U_j}{\lambda_j}^2\ =\ S_{\lambda_j}^{\frac p{p-2}}\ \le\ S_{\lambda_{\min}}^{\frac p{p-2}} .
\]
Hence $\sup_j\|U_j\|_{H^1}<\infty$, and in particular, $M(\lambda_j)$ is bounded.

Now let a subsequence of $(\lambda_j)$ be given. By the uniform bound and Lemma~\ref{lem:branchcompact}, a further subsequence, not relabeled, satisfies $U_j\rightharpoonup U$ weakly in $H^1(\BN)$ and $U_j\to U$ in $L^p(\BN)$, where $U$ is a positive solution in $H^1(\BN)$ of \eqref{eq:uncon} with $\lambda=\bar\lambda$. By Theorem~\ref{thm:MS}(c), $U=U_{\bar\lambda}\circ{T}$ for some isometry ${T}$ of $\BN$. Since $\|\cdot\|_2$ and $\normlam{\cdot}{\bar\lambda}$ are invariant under isometries, \eqref{eq:branchid} gives
\begin{equation}\label{eq:limnorms}
\|U\|_2^2=M(\bar\lambda),\qquad \normlam{U}{\bar\lambda}^2=S_{\bar\lambda}^{\frac p{p-2}} .
\end{equation}

It remains to show that the masses converge. For every $j$,
\[
\normlam{U_j}{\lambda_j}^2\ =\ \normL{U_j}^2+(\La-\lambda_j)\,\|U_j\|_2^2 .
\]
The left-hand side equals $S_{\lambda_j}^{p/(p-2)}$, which converges to $S_{\bar\lambda}^{p/(p-2)}=\normL{U}^2+(\La-\bar\lambda)\|U\|_2^2$ by Lemma~\ref{lem:Sprop} and \eqref{eq:limnorms}. The functionals $u\mapsto\normL{u}^2$ and $u\mapsto\|u\|_2^2$ are convex and continuous on $H^1(\BN)$, the first by \eqref{eq:poincare}, and hence weakly lower semicontinuous. Since $(U_j)$ is bounded in $H^1(\BN)$, we may pass to a further subsequence along which $\normL{U_j}^2\to\Theta_1$ and $\|U_j\|_2^2\to\Theta_2$. We obtain
\[
\Theta_1+(\La-\bar\lambda)\,\Theta_2\ =\ \normL{U}^2+(\La-\bar\lambda)\,\|U\|_2^2,
\qquad
\Theta_1\ \ge\ \normL{U}^2,\qquad \Theta_2\ \ge\ \|U\|_2^2 .
\]
Since $\La-\bar\lambda>0$, both inequalities are equalities. In particular,
\[
M(\lambda_j)=\|U_j\|_2^2\ \longrightarrow\ \|U\|_2^2=M(\bar\lambda)
\]
along this subsequence. Since the initial subsequence was arbitrary, $M(\lambda_j)\to M(\bar\lambda)$.
\end{proof}

\subsection{The derivative of $P$ along the branch}\label{sec:action}

\begin{proposition}\label{prop:action}
Let $N\ge3$ and $2<p<2^*$. Then $\lambda\mapsto S_\lambda$ and $P$ are of class $C^1$ on $(-\infty,\La)$,
\begin{equation}\label{eq:Pprime}
\frac{d}{d\lambda}S_\lambda=-\frac{M(\lambda)}{P(\lambda)^{2/p}},\qquad P'(\lambda)=-\frac{p}{p-2}\,M(\lambda),
\end{equation}
and the quotient $M(\lambda)/P(\lambda)^{2/p}=\|U_\lambda\|_2^2/\|U_\lambda\|_p^2$ is nondecreasing in $\lambda$. Moreover, for every $\lambda'<\La$,
\[
\int_{\lambda'}^{\La}M(\lambda)\,d\lambda\ \le\ \frac{p-2}{p}\,P(\lambda')\ <\ \infty,\qquad\text{and hence}\qquad \liminf_{\lambda\to\La^-}\,(\La-\lambda)\,M(\lambda)=0 .
\]
\end{proposition}

\begin{proof}
Let $D(\lambda):=-M(\lambda)P(\lambda)^{-2/p}$ and $\lambda,\nu<\La$. We have $\normlam{U_\lambda}{\nu}^2=\normlam{U_\lambda}{\lambda}^2-(\nu-\lambda)M(\lambda)$, where $\normlam{U_\lambda}{\lambda}^2=P(\lambda)$ and $P(\lambda)^{1-2/p}=S_\lambda$ by \eqref{eq:branchid}. Using $U_\lambda$ as a test function in \eqref{eq:Slam} at the level $\nu$, we get
\[
S_\nu\ \le\ \frac{\normlam{U_\lambda}{\nu}^2}{\|U_\lambda\|_p^2}=S_\lambda+D(\lambda)\,(\nu-\lambda).
\]
Exchanging $\lambda$ and $\nu$, we obtain, for $\lambda<\nu$,
\[
D(\nu)\ \le\ \frac{S_\nu-S_\lambda}{\nu-\lambda}\ \le\ D(\lambda).
\]
So $D$ is nonincreasing, and it is continuous by Theorem~\ref{thm:branch}(iii). Letting $\nu\downarrow\lambda$ in the last display, and then $\lambda\uparrow\nu$, shows that $\lambda\mapsto S_\lambda$ is differentiable with derivative $D$. By \eqref{eq:branchid}, $P=S_\lambda^{p/(p-2)}$ and $S_\lambda^{2/(p-2)}=P^{2/p}$, and therefore $P'=\frac{p}{p-2}S_\lambda^{2/(p-2)}D=-\frac{p}{p-2}M$. For $\lambda'<\lambda''<\La$ this gives
\[
\int_{\lambda'}^{\lambda''}M(\lambda)\,d\lambda=\frac{p-2}{p}\big(P(\lambda')-P(\lambda'')\big)\le\frac{p-2}{p}\,P(\lambda'),
\]
and we let $\lambda''\to\La$. If $(\La-\lambda)M(\lambda)\ge c>0$ held for $\lambda$ close to $\La$, the integral would diverge.
\end{proof}
\section{Proof of Theorem \ref{thm:masses}}\label{sec:masses}

By Theorem \ref{thm:branch}(i), $\Ad=\{M(\lambda)^{1/2}:\ \lambda\in(-\infty,\La)\}$. So $\Ad$ is determined by the range of the continuous function $M$ on $(-\infty,\La)$. By Theorem \ref{thm:branch}(ii) and (iv), its behavior at the two ends is
\begin{equation}\label{eq:ends}
\lim_{\lambda\to-\infty}M(\lambda)=
\begin{cases}
+\infty, & 2<p<\bar p,\\[2pt]
\|Q\|_{L^2(\RN)}^2, & p=\bar p,\\[2pt]
0, & \bar p<p<2^*,
\end{cases}
\qquad\qquad
\lim_{\lambda\to\La^-}M(\lambda)=+\infty .
\end{equation}

 \begin{lemma}\label{lem:infpos}
Let $2<p\le\bar p$, so that $\theta p=\frac{N(p-2)}{2}\le2$ in \eqref{eq:gn2}. Then, for every $\lambda<\La$,
\[
M(\lambda)^{\frac{(1-\theta)p}{2}}\ \ge\ S_N^{\frac{\theta p}{2}}\,S_{N,p}^{\frac{p}{p-2}\left(1-\frac{\theta p}{2}\right)} .
\]
In particular, $\inf_{\lambda<\La}M(\lambda)>0$, and $M(\lambda)\ge S_N^{N/2}$ for every $\lambda<\La$ if $p=\bar p$.
\end{lemma}

\begin{proof}
By \eqref{eq:branchid} and since $\lambda<\La$, $P(\lambda)=\normlam{U_\lambda}{\lambda}^2\ge\normL{U_\lambda}^2$. Hence \eqref{eq:gn2} gives
\[
P(\lambda)=\|U_\lambda\|_p^p\ \le\ S_N^{-\theta p/2}\,M(\lambda)^{\frac{(1-\theta)p}{2}}\,\normL{U_\lambda}^{\theta p}\ \le\ S_N^{-\theta p/2}\,M(\lambda)^{\frac{(1-\theta)p}{2}}\,P(\lambda)^{\theta p/2} .
\]
We divide by $P(\lambda)^{\theta p/2}$ and use $1-\frac{\theta p}{2}\ge0$ and $P(\lambda)\ge S_{N,p}^{p/(p-2)}$, which holds by \eqref{eq:nondeg}. For $p=\bar p$ we have $\theta p=2$ and $(1-\theta)p=\frac4N$.
\end{proof}

\begin{proof}[Proof of Theorem~\ref{thm:masses}, except its uniqueness statements]
\emph{(i) The mass-subcritical case.} Since $M$ is continuous and $M\to+\infty$ at both ends of $(-\infty,\La)$ by \eqref{eq:ends}, $M$ attains its minimum $m_0=M(\lambda_m)$ at some $\lambda_m<\La$, and $m_0>0$ by Lemma \ref{lem:infpos}. By the intermediate value theorem,
\[
M\big((-\infty,\lambda_m]\big)=M\big([\lambda_m,\La)\big)=[m_0,\infty).
\]
Hence $\Ad=[a_*,\infty)$ with $a_*:=\sqrt{m_0}$, and for every $a>a_*$ there are $\lambda_1(a)<\lambda_m<\lambda_2(a)$ with $M(\lambda_1(a))=M(\lambda_2(a))=a^2$. 

If $U_{\lambda_1(a)}\circ T=U_{\lambda_2(a)}$ for an isometry $T$, then this function solves \eqref{eq:uncon} with both $\lambda=\lambda_1(a)$ and $\lambda=\lambda_2(a)$, which is impossible because $\lambda_1(a)\neq\lambda_2(a)$ and $U_{\lambda_2(a)}>0$.

Next, suppose that $\lambda_1(a_k)\ge-R$ for some $R>0$ and some sequence $a_k\to\infty$. Then $\lambda_1(a_k)\in[-R,\lambda_m]$, and therefore
\[
a_k^2=M(\lambda_1(a_k))\le\max_{[-R,\lambda_m]}M<\infty ,
\]
which is a contradiction. Hence $\lambda_1(a)\to-\infty$ as $a\to\infty$. Similarly, $\lambda_2(a)\to\La$. The Euclidean comparison in the statement is the classical existence of minimizers for every mass in the mass-subcritical range \cite{L1,L2}.

\smallskip
\emph{(ii) The mass-critical case.} Let $a>\|Q\|_{L^2(\RN)}$. By \eqref{eq:ends} there is $\lambda'<\La$ with $M(\lambda')<a^2$, and there is $\lambda''\in(\lambda',\La)$ with $M(\lambda'')>a^2$. By the intermediate value theorem on $[\lambda',\lambda'']$ there is $\lambda_a$ with $M(\lambda_a)=a^2$, so $a\in\mathcal A_{\bar p}$. This proves $(\|Q\|_{L^2(\RN)},\infty)\subseteq\mathcal A_{\bar p}$, and in particular, $\inf\mathcal A_{\bar p}\le\|Q\|_{L^2(\RN)}$. Moreover, $\inf\mathcal A_{\bar p}=\big(\inf_{\lambda<\La}M(\lambda)\big)^{1/2}\ge S_N^{N/4}$ by Lemma~\ref{lem:infpos}.

For the multipliers, let $(u_k,\mu_k)$ be positive solutions of \eqref{eq:P}--\eqref{eq:mass} with $a=a_k$. By Theorem~\ref{thm:branch}(i), $\mu_k<\La$ and $M(\mu_k)=a_k^2$. If $\mu_k\to-\infty$, then $a_k^2=M(\mu_k)\to\|Q\|_{L^2(\RN)}^2$ by \eqref{eq:ends}. 
Now let $a_k\to\infty$. For every $\lambda'<\La$, $M$ is bounded on $(-\infty,\lambda']$ by Theorem~\ref{thm:branch}(iii) and \eqref{eq:ends}, so $\mu_k>\lambda'$ for all large $k$. Hence $\mu_k\to\La$. Conversely, if $\mu_k\to\La$, then $a_k^2=M(\mu_k)\to+\infty$ by \eqref{eq:ends}.

On $\RN$, by contrast, the Nehari and Pohozaev identities \cite{BL1} show that a positive solution $u\in H^1(\RN)$ of $-\Delta u+\omega u=u^{p-1}$ exists only for $\omega>0$, and by \cite{GNN,Kw} it is a translate of $\omega^{\alpha}Q(\sqrt\omega\,\cdot)$, whose mass is $\|Q\|_{L^2(\RN)}$ at $p=\bar p$.

\smallskip
\emph{(iii) The mass-supercritical case.} Let $a>0$ be arbitrary. By \eqref{eq:ends}, $M(\lambda)\to0$ as $\lambda\to-\infty$, so there is $\lambda'$ with $M(\lambda')<a^2$, and by Theorem~\ref{thm:branch}(iv) there is $\lambda''\in(\lambda',\La)$ with $M(\lambda'')>a^2$. Then $a\in\Ad$ by the intermediate value theorem. Hence $\Ad=(0,\infty)$.

The statements on the multipliers follow as in (ii). For $a_k\to0\Rightarrow\mu_k\to-\infty$, note that, for every $\lambda'<\La$, $M$ is bounded below by a positive constant on $[\lambda',\La)$, since it is continuous and positive there and tends to $+\infty$ at $\La$.

Finally, let $p\ge\bar p$. By Theorem~\ref{thm:branch}(iii) and \eqref{eq:ends}, $M$ is bounded on $(-\infty,0]$, so $a_+<\infty$. If $(u,\mu)$ is a positive solution of mass $a>a_+$, then $M(\mu)=a^2>a_+^2$ by Theorem~\ref{thm:branch}(i), and hence $\mu>0$.
\end{proof}
If case (b) of Corollary~\ref{cor:dich} occurs, then $\|Q\|_{L^2(\RN)}\in\mathcal A_{\bar p}$. Indeed, the minimizer $U_{\mu_a}$ of mass $a\in(a_c,\|Q\|_{L^2(\RN)})$ satisfies $M(\mu_a)<\|Q\|_{L^2(\RN)}^2$, and $M(\lambda)\to\infty$ as $\lambda\to\La^-$, so $M(\lambda)=\|Q\|_{L^2(\RN)}^2$ for some $\lambda\in(\mu_a,\La)$.

We now describe the ground states in the mass-subcritical case, using $K_p$ and $a_0$ from \eqref{eq:Kp}.

\begin{corollary}\label{cor:subcritmin}
Let $2<p<\bar p$, and let $a_*$ be the threshold of Theorem~\ref{thm:masses}(i).
\begin{enumerate}[(i)]
\item $0<K_p<\infty$, $K_p$ is attained, and $a_*\le a_0$.
\item $m(a)=\tfrac12\La a^2$ for $0<a\le a_0$, and $m(a)<\tfrac12\La a^2$ for $a>a_0$. The infimum $m(a)$ is attained if and only if $a\ge a_0$, and then it is attained by a positive solution of \eqref{eq:P}--\eqref{eq:mass}, which coincides with $U_\mu$ up to an isometry for some $\mu<\La$.
\item The set $\{a>0:\ m(a)<0\}$ is nonempty, and $a_0\le\inf\{a>0:\ m(a)<0\}$. Moreover, $a_*\le a_{\mathrm{AS}}$, where $a_{\mathrm{AS}}$ is the threshold of \cite[Theorem~4.1]{AS} for the pure power.
\item If $m(a)<0$, then every global minimizer of $E$ on $S(a)$ solves \eqref{eq:P} with a negative multiplier. In particular, for every sufficiently large $a$, the solution $U_{\lambda_2(a)}$ of Theorem~\ref{thm:masses}(i) is not a global minimizer.
\end{enumerate}
\end{corollary}

\begin{proof}
(i) and (ii). By Lemma~\ref{lem:Kp}, $K_p$ is finite and attained, $m(a)=\tfrac12\La a^2$ for $a\le a_0$ and $m(a)<\tfrac12\La a^2$ for $a>a_0$, $m(a)$ is not attained for $a<a_0$, and $m(a_0)$ is attained by $U_\mu\circ T$ for some $\mu<\La$. For $a>a_0$, Proposition~\ref{thm:C} gives a minimizer of the same form. In particular, $(a_0,\infty)\subseteq\Ad=[a_*,\infty)$, so $a_*\le a_0$.

\smallskip
(iii) Fix $v\in S(1)$. Since $E(av)=\frac{a^2}{2}\|\nabla_{\BN}v\|_2^2-\frac{a^p}{p}\|v\|_p^p$ and $p>2$, $m(a)<0$ for every large $a$. If $m(a)<0$, then $m(a)<\tfrac12\La a^2$, so $a>a_0$ by (ii). Finally, $f(s)=|s|^{p-2}s$ is odd and continuous, and it satisfies the assumptions of \cite{AS}. Hence \cite[Theorem~4.1]{AS} gives a positive solution of \eqref{eq:P}--\eqref{eq:mass} for every $a>a_{\mathrm{AS}}$, and therefore $(a_{\mathrm{AS}},\infty)\subseteq\Ad=[a_*,\infty)$, i.e., $a_*\le a_{\mathrm{AS}}$.

\smallskip
(iv) Let $u$ be a global minimizer of $E$ on $S(a)$. By Lemma~\ref{lem:minsol},
\[
\mu a^2=\|\nabla_{\BN}u\|_2^2-\|u\|_p^p=2E(u)-\Big(1-\frac2p\Big)\|u\|_p^p<0 ,
\]
since $E(u)=m(a)<0$. By (iii), $m(a)<0$ for every large $a$, and $\lambda_2(a)\to\La>0$ as $a\to\infty$ by Theorem~\ref{thm:masses}(i). So, for large $a$, $U_{\lambda_2(a)}$ has a positive multiplier and is not a global minimizer.
\end{proof}

The uniqueness statement of Theorem~\ref{thm:masses}(i) identifies the ground states of large mass.

\begin{corollary}\label{cor:large}
Let $2<p<\bar p$, set $\gamma:=2\alpha-\frac N2>0$, let $\lambda_*$ be as in Theorem~\ref{thm:branch}(v), and for $a\ge M(\lambda_*)^{1/2}$, let ${\lambda_{\mathrm g}}(a)$ be the unique $\lambda\le\lambda_*$ with $M(\lambda)=a^2$. There is $\bar a>0$ such that the following hold.
\begin{enumerate}[(i)]
\item For every $a\ge\bar a$, $m(a)$ is attained, and every global minimizer of $E$ on $S(a)$ equals $\pm U_{{\lambda_{\mathrm g}}(a)}\circ T$ for an isometry $T$ of $\BN$.
\item $m\in C^1\big((\bar a,\infty)\big)$, and $m'(a)={\lambda_{\mathrm g}}(a)\,a<0$ for $a>\bar a$.
\item As $a\to\infty$,
\begin{gather*}
{\lambda_{\mathrm g}}(a)=-\Big(\frac{a}{\|Q\|_{L^2(\RN)}}\Big)^{\frac2\gamma}\big(1+o(1)\big),\\
m(a)=-\frac{\gamma}{2(\gamma+1)}\,\|Q\|_{L^2(\RN)}^2\Big(\frac{a}{\|Q\|_{L^2(\RN)}}\Big)^{2+\frac2\gamma}\big(1+o(1)\big).
\end{gather*}
\end{enumerate}
\end{corollary}

\begin{proof}
Theorem~\ref{thm:branch}(v) and Lemma~\ref{lem:C1} are proved in Section~\ref{sec:mono} without using this corollary. By Theorem~\ref{thm:branch}(v) and its proof, the restriction of $M$ to $(-\infty,\lambda_*]$ is a bijection onto $[M(\lambda_*),\infty)$, and $M'<0$ there. So ${\lambda_{\mathrm g}}$ is well defined and of class $C^1$ for $a>M(\lambda_*)^{1/2}$, and
\[
2a=M'\big({\lambda_{\mathrm g}}(a)\big)\,\lambda_{\mathrm g}'(a).
\]

\smallskip
(i) If $v\in S(b)$ and $E(v)<0$, then $E(\tau v)=\tau^2E(v)-\frac{\tau^p-\tau^2}{p}\|v\|_p^p<0$ for every $\tau>1$. By Corollary~\ref{cor:subcritmin}(iii), there is therefore $a_->0$ with $m(a)<0$ for every $a>a_-$. For such $a$, $m(a)<\frac12\La a^2$, so $m(a)$ is attained by Corollary~\ref{cor:subcritmin}(ii). Let $u$ be a global minimizer of $E$ on $S(a)$, $a>a_-$. Then $|u|\in S(a)$ and $E(|u|)=E(u)$, so $|u|$ is also a global minimizer. By Lemma~\ref{lem:minsol}, $|u|=U_\mu\circ T$ for an isometry $T$, where $\mu=(\|\nabla_{\BN}u\|_2^2-\|u\|_p^p)/a^2$ is also the multiplier of $u$. In particular, $M(\mu)=a^2$, and $\mu<0$ by Corollary~\ref{cor:subcritmin}(iv). The function $u$ is a weak solution of \eqref{eq:P}, so it is continuous by the bootstrap in the proof of Lemma~\ref{lem:Sattained}. Since $|u|>0$ and $\BN$ is connected, $u=\pm|u|$.

Next, there is $\bar a>\max\{a_-,M(\lambda_*)^{1/2}\}$ such that every global minimizer of mass $a\ge\bar a$ has a multiplier $\mu\le\lambda_*$. If $\lambda_*\ge0$, this holds for every such $\bar a$, because $\mu<0$. If $\lambda_*<0$ and the claim fails, there are $a_k\to\infty$ and global minimizers of mass $a_k$ whose multipliers satisfy $\lambda_*<\mu_k<0$, and then $a_k^2=M(\mu_k)\le\max_{[\lambda_*,0]}M<\infty$ by Theorem~\ref{thm:branch}(iii), a contradiction. For $a\ge\bar a$ we thus have $\mu\le\lambda_*$ and $M(\mu)=a^2$, so $\mu={\lambda_{\mathrm g}}(a)$.

\smallskip
(ii) By Lemma~\ref{lem:C1}, the map $\lambda\mapsto U_\lambda$ is of class $C^1$ into $H^1(\BN)$, with derivative $\dot U_\lambda:=\partial_\lambda U_\lambda$. Since $E\in C^1(H^1(\BN))$, the map $\lambda\mapsto E(U_\lambda)$ is of class $C^1$, and testing the equation of $U_\lambda$ with $\dot U_\lambda$ gives
\[
\frac{d}{d\lambda}E(U_\lambda)=\int_{\BN}\big(\nabla_{\BN}U_\lambda\cdot\nabla_{\BN}\dot U_\lambda-U_\lambda^{p-1}\dot U_\lambda\big)\dV=\lambda\int_{\BN}U_\lambda\dot U_\lambda\dV=\frac\lambda2\,M'(\lambda).
\]
By (i), $m(a)=E(U_{{\lambda_{\mathrm g}}(a)})$ for $a\ge\bar a$, and the chain rule gives $m'(a)=\frac{{\lambda_{\mathrm g}}(a)}{2}M'({\lambda_{\mathrm g}}(a))\,\lambda_{\mathrm g}'(a)={\lambda_{\mathrm g}}(a)\,a$ for $a>\bar a$. This is negative, because ${\lambda_{\mathrm g}}(a)<0$ by (i).

\smallskip
(iii) Since $M$ is bounded on compact subsets of $(-\infty,\La)$, ${\lambda_{\mathrm g}}(a)\to-\infty$ as $a\to\infty$. With $\omega=-{\lambda_{\mathrm g}}(a)$, Theorem~\ref{thm:branch}(ii) reads $\omega^{-\gamma}a^2\to\|Q\|_{L^2(\RN)}^2$, which is the first claim. By (ii), $m'(s)=-\|Q\|_{L^2(\RN)}^{-2/\gamma}s^{1+2/\gamma}\big(1+o(1)\big)$ as $s\to\infty$. The integral of the right-hand side over $(\bar a,\infty)$ diverges, so integrating from $\bar a$ to $a$ gives the second claim.
\end{proof}
Since $\alpha(p-2)=1$, the rescaled Euclidean ground state $Q_\omega:=\omega^\alpha Q(\sqrt\omega\,\cdot)$ satisfies, with the Euclidean energy $E_{\RN}(u):=\frac12\|\nabla u\|_{L^2(\RN)}^2-\frac1p\|u\|_{L^p(\RN)}^p$,
\[
\|Q_\omega\|_{L^2(\RN)}=\omega^{\gamma/2}\|Q\|_{L^2(\RN)},\qquad E_{\RN}(Q_\omega)=\omega^{\gamma+1}E_{\RN}(Q),
\]
and $E_{\RN}(Q)=\frac12\|\nabla Q\|_{L^2(\RN)}^2-\kappa=-\frac{\gamma}{2(\gamma+1)}\|Q\|_{L^2(\RN)}^2$ by \eqref{eq:pohozaev}. So the leading term of $m(a)$ in Corollary~\ref{cor:large}(iii) is the energy of the function $Q_\omega$ whose mass is $a$.

\section{Second-order energy expansion as $\lambda\to-\infty$ at the mass-critical exponent}\label{sec:second}

Let $p=\bar p$ and $a<\|Q\|_{L^2(\RN)}$. By Proposition~\ref{thm:C}, Lemma~\ref{lem:minsol} and Theorem~\ref{thm:branch}(i), $m(a)<\tfrac12\La a^2$ if and only if $\Et(U_\lambda)<0$ for some $\lambda$ with $M(\lambda)=a^2$. Testing the equation of $U_\lambda$ with $U_\lambda$ gives $\|\nabla_{\BN}U_\lambda\|_2^2=\lambda M(\lambda)+P(\lambda)$, and hence
\begin{equation}\label{eq:branchE}
\Et(U_\lambda)=\tfrac12(\lambda-\La)\,M(\lambda)+\frac{p-2}{2p}\,P(\lambda).
\end{equation}
At $p=\bar p$ both terms are of order $\omega=-\lambda$ by Theorem~\ref{thm:branch}(ii), and their leading terms cancel. In this section we compute the next order.

\smallskip
Throughout this section, $p=\bar p=2+\tfrac4N$, so that $\alpha=\tfrac N4$, $2\alpha-\tfrac N2=0$ and $p\alpha-\tfrac N2=1$. The functions $v_\omega$ and $V_\omega$ are as in Section~\ref{sec:D}. We set
\[
M_2:=\int_{\RN}Q^2\,dy,\qquad Z:=\int_{\RN}|y|^2Q^2\,dy,\qquad Y:=\int_{\RN}|y|^2|\nabla Q|^2\,dy ,
\]
which are finite by Lemma~\ref{lem:Q}. At $p=\bar p$, \eqref{eq:MPexact} reads
\[
M(-\omega)=\sigma_{N-1}\int_0^\infty v_\omega^2\,V_\omega\,s^{N-1}\,ds,\qquad
P(-\omega)=\omega\,\sigma_{N-1}\int_0^\infty v_\omega^p\,V_\omega\,s^{N-1}\,ds .
\]
Finally, $L_+:=-\Delta+1-(p-1)Q^{p-2}$ denotes the linearization of \eqref{eq:Qeq} at $Q$, and $H^2_{\rm rad}(\RN)$ and $L^2_{\rm rad}(\RN)$ denote the subspaces of radial functions.

\smallskip
The expansion rests on the following identities of $Q$ at $p=\bar p$.

\begin{lemma}\label{lem:identQ}
\begin{enumerate}[(a)]
\item $Y=\tfrac12Z+\tfrac{N^2}{4}M_2$ and
$
\int_{\RN}|y|^2Q^p\,dy=\tfrac32Z+\big(\tfrac{N^2}{4}-N\big)M_2.
$
\item $Q,\Psi\in C^\infty(\RN)\cap H^2(\RN)$, where $\Psi:=\tfrac N2Q+y\cdot\nabla Q$, and
\[
L_+Q=-(p-2)Q^{p-1},\qquad L_+\Psi=-2Q\quad\text{in }\RN .
\]

\item $Z\ge\tfrac N2\,M_2$.
\item $L_+$ is an isomorphism of $H^2_{\rm rad}(\RN)$ onto $L^2_{\rm rad}(\RN)$.
\end{enumerate}
\end{lemma}

\begin{proof}
(a) We test \eqref{eq:Qeq} with $|y|^2Q$. Since
\[
\int_{\RN}\nabla Q\cdot\nabla(|y|^2Q)\,dy=Y+2\int_{\RN}Q\,y\cdot\nabla Q\,dy=Y-NM_2 ,
\]
where we used $\int Q\,y\cdot\nabla Q=\tfrac12\int y\cdot\nabla(Q^2)=-\tfrac N2M_2$, we obtain
\begin{equation}\label{eq:idA}
Y-NM_2+Z=\int_{\RN}|y|^2Q^p\,dy .
\end{equation}
Next we test \eqref{eq:Qeq} with $X\cdot\nabla Q$, where $X(y):=|y|^2y$. Then $\partial_iX_j=2y_iy_j+|y|^2\delta_{ij}$ and $\operatorname{div}X=(N+2)|y|^2$. Since $Q$ is radial, $(y\cdot\nabla Q)^2=|y|^2|\nabla Q|^2$, and integration by parts gives
\[
\int(-\Delta Q)\,X\cdot\nabla Q=\int\partial_iX_j\,\partial_iQ\,\partial_jQ-\tfrac12\int\operatorname{div}X\,|\nabla Q|^2=3Y-\tfrac{N+2}{2}Y=\tfrac{4-N}{2}\,Y.
\]
Moreover, $\int Q\,X\cdot\nabla Q=-\tfrac{N+2}{2}Z$ and $\int Q^{p-1}X\cdot\nabla Q=-\tfrac{N+2}{p}\int|y|^2Q^p$. Therefore
\begin{equation}\label{eq:idB}
\frac{4-N}{2}\,Y-\frac{N+2}{2}\,Z=-\frac{N+2}{p}\int_{\RN}|y|^2Q^p\,dy .
\end{equation}
Inserting \eqref{eq:idA} into \eqref{eq:idB} and multiplying by $2p$, we get
\[
\big(p(4-N)+2(N+2)\big)Y=(p-2)(N+2)Z+2N(N+2)M_2 .
\]
For $p=2+\frac4N$, we have $p(4-N)+2(N+2)=\frac{8(N+2)}{N}$ and $(p-2)(N+2)=\frac{4(N+2)}{N}$, so $Y=\frac12Z+\frac{N^2}{4}M_2$. The second identity follows by inserting this into \eqref{eq:idA}.

\smallskip
(b) Since $Q>0$ and $t\mapsto t^{p-1}$ is smooth on $(0,\infty)$, a bootstrap in \eqref{eq:Qeq} gives $Q\in C^\infty(\RN)$, and $Q\in H^2(\RN)$ because $\Delta Q=Q-Q^{p-1}\in L^2(\RN)$. The radial form $Q''=-\frac{N-1}{s}Q'+Q-Q^{p-1}$ of \eqref{eq:Qeq} and its derivative show that $Q''$ and $Q'''$ decay exponentially, as $Q$ and $Q'$ do by Lemma~\ref{lem:Q}. Hence $y\cdot\nabla Q\in H^2(\RN)$, and so $\Psi\in H^2(\RN)$. The first identity is \eqref{eq:Qeq} rewritten, since $L_+Q=-\Delta Q+Q-(p-1)Q^{p-1}=Q^{p-1}-(p-1)Q^{p-1}$. For $\tau>0$, the function $Q_\tau(y):=\tau^{N/2}Q(\tau y)$ solves
\[
-\Delta Q_\tau+\tau^2Q_\tau=Q_\tau^{p-1},
\]
because $\tfrac N2+2=\tfrac N2(p-1)$ exactly when $p=\bar p$. Since $\frac{d}{d\tau}Q_\tau\big|_{\tau=1}=\Psi$, differentiating this equation at $\tau=1$ gives $-\Delta\Psi+2Q+\Psi-(p-1)Q^{p-2}\Psi=0$, i.e., $L_+\Psi=-2Q$.

\smallskip
(c) By Lemma~\ref{lem:Q}, $\|\nabla Q\|_{L^2(\RN)}^2=2\kappa=\tfrac N2M_2$. Hence by the Cauchy--Schwarz inequality,
\[
\frac N2M_2=-\int_{\RN}Q\,y\cdot\nabla Q\,dy\le Z^{1/2}\,\|\nabla Q\|_{L^2(\RN)}=Z^{1/2}\Big(\frac N2M_2\Big)^{1/2},
\]
and therefore $Z\ge\tfrac N2M_2$.

\smallskip
(d) Write $A:=-\Delta+1$, let $R:=A^{-1}$, which maps $L^2(\RN)$ into $H^2(\RN)$, and set $\mathcal V:=-(p-1)Q^{p-2}$ and $\mathcal W:=\mathcal VR$, so that $L_+=A+\mathcal V=(I+\mathcal W)A$ on $H^2(\RN)$. Since $Q$ is radial, $R$ and multiplication by $\mathcal V$ commute with rotations, so $A$ maps $H^2_{\rm rad}$ onto $L^2_{\rm rad}$ with inverse $R$, and $\mathcal W$ maps $L^2_{\rm rad}$ into $L^2_{\rm rad}$. The operator $\mathcal W$ is compact on $L^2(\RN)$. Indeed, $R$ is bounded into $H^2$, so for every $\rho>0$, the operator $(\mathcal V\chi_{\{|y|<\rho\}})R$ is compact by the Rellich--Kondrachov theorem, and $\|\mathcal W-(\mathcal V\chi_{\{|y|<\rho\}})R\|_{L^2\to L^2}\le\sup_{|y|\ge\rho}|\mathcal V|\to0$ as $\rho\to\infty$ because $Q$ decays exponentially. Hence $\mathcal W$ is compact on $L^2_{\rm rad}$. Moreover, $I+\mathcal W$ is injective on $L^2_{\rm rad}$. If $u\in L^2_{\rm rad}$ and $(I+\mathcal W)u=0$, then $f:=Ru\in H^2_{\rm rad}$ satisfies $L_+f=0$. By \cite[Lemma~2.1]{CGNT} (see also \cite{We85}), for every $N\ge3$ and $2<p<2^*$, the kernel of $L_+$ in $H^2(\RN)$ is spanned by $\partial_1Q,\dots,\partial_NQ$. So $f=\sum_jc_j\partial_jQ$. Since $Q$ is even, each $\partial_jQ$ is odd, so $f$ is odd. Since $f$ is radial, it is also even. Hence $f=0$ and $u=Af=0$. By the Fredholm alternative, $I+\mathcal W$ is invertible on $L^2_{\rm rad}$ with bounded inverse. Since $A$ is an isomorphism from $H^2_{\rm rad}$ onto $L^2_{\rm rad}$, so is $L_+=(I+\mathcal W)A$.
\end{proof}
We can now state the expansion.
\begin{proposition}\label{prop:second}
Let $N\ge3$ and $p=\bar p$. Let $Q_1\in H^2_{\rm rad}(\RN)$ be the solution of
\begin{equation*}
L_+Q_1=f,\qquad f(y):=\frac{N-1}{3}\,y\cdot\nabla Q(y),
\end{equation*}
which exists and is unique by Lemma~\ref{lem:identQ}(d). Then, as $\omega\to+\infty$,
\begin{enumerate}[(i)]
\item $\omega\,(v_\omega-Q)\to Q_1$ in $H^2(\RN)$,
\item $M(-\omega)=M_2+o(\omega^{-1})$ and $P(-\omega)=\omega\|Q\|_{L^p(\RN)}^p+P_1+o(1)$, where $P_1:=\tfrac{N-1}{4}Z+\tfrac{(N-1)N^2}{8}M_2$,
\item $\displaystyle \Et(U_{-\omega})\ \longrightarrow\ \ell:=\frac{N-1}{8(N+2)}\Big(2Z-(N-2)M_2\Big)\ \ge\ \frac{N-1}{4(N+2)}\,M_2\ >0 .$
\end{enumerate}
\end{proposition}

\begin{proof}
\textbf{Step 1: a uniform decay.} By Lemma~\ref{lem:tails}(c), $v_\omega(s)\le Ce^{-s/2}$ for all $s\ge0$ and $\omega\ge\omega_0$, so $g_\omega:=v_\omega-v_\omega^{p-1}$ satisfies the same bound. We write \eqref{eq:veq} as $(\chi_\omega v_\omega')'=\chi_\omega g_\omega$, where $\chi_\omega(t):=t^{N-1}V_\omega(t)=\omega^{\frac{N-1}{2}}\sinh^{N-1}(t/\sqrt\omega)$. For $t\ge1$, the coefficient $a_\omega:=\chi_\omega'/\chi_\omega=\frac{N-1}{t}h(t/\sqrt\omega)$ is at most $2(N-1)$, because $h(x)\le1+x$. Fix $s\ge2$. The mean value theorem gives $\xi\in[s-1,s+1]$ with $|v_\omega'(\xi)|=\frac12|v_\omega(s+1)-v_\omega(s-1)|\le\sup_{[s-1,s+1]}v_\omega$. Integrating $v_\omega''=g_\omega-a_\omega v_\omega'$ from $\xi$ to $t\in[s-1,s+1]$ gives
\[
|v_\omega'(t)|\ \le\ |v_\omega'(\xi)|+2\sup_{[s-1,s+1]}|g_\omega|+2(N-1)\,\Big|\int_\xi^t|v_\omega'|\Big| ,
\]
and Gronwall's inequality gives $|v_\omega'(t)|\le\big(\sup_{[s-1,s+1]}v_\omega+2\sup_{[s-1,s+1]}|g_\omega|\big)e^{4(N-1)}\le Ce^{-s/2}$. For $0\le t\le2$, we have $1\le\chi_\omega(t)/t^{N-1}\le C$, and $v_\omega'(0)=0$ gives $|v_\omega'(t)|=\chi_\omega(t)^{-1}\big|\int_0^t\chi_\omega g_\omega\big|\le Ct$. Since also $a_\omega(t)\le C/t$ on $(0,2]$, we get $|a_\omega v_\omega'|\le C$ there, and the equation bounds $v_\omega''$. Altogether
\begin{equation}\label{eq:unifdecay}
v_\omega(s)+|v_\omega'(s)|+|v_\omega''(s)|\le Ce^{-s/2}\quad\text{for all }s\ge0\text{ and }\omega\ge\omega_0 .
\end{equation}
In particular, the radial function $y\mapsto v_\omega(|y|)$, still denoted $v_\omega$, belongs to $H^2_{\rm rad}(\RN)$ and $\|v_\omega\|_{H^2}\le C$. Finally, $\|v_\omega-Q\|_{L^\infty(\RN)}\to0$ by Lemma~\ref{lem:limit} and \eqref{eq:unifdecay}. 

\medskip
\textbf{Step 2: a first-order bound.} Set $\delta_\omega:=v_\omega-Q\in H^2_{\rm rad}(\RN)$. Subtracting \eqref{eq:Qeq} from \eqref{eq:veq}, we obtain
\begin{equation}\label{eq:deq}
L_+\delta_\omega=\mathcal G_\omega+\mathcal N_\omega,\qquad \mathcal G_\omega:=\frac{N-1}{s}\big(h(s/\sqrt\omega)-1\big)v_\omega',\qquad \mathcal N_\omega:=v_\omega^{p-1}-Q^{p-1}-(p-1)Q^{p-2}\delta_\omega .
\end{equation}
Identity \eqref{eq:deq} holds pointwise on $(0,\infty)$, and $\mathcal G_\omega$ is continuous at $s=0$ because $v_\omega'(0)=0$ and $v_\omega\in C^2$. All terms are radial and belong to $L^2(\RN)$ by \eqref{eq:unifdecay}, so \eqref{eq:deq} also holds in $L^2_{\rm rad}(\RN)$. We estimate the two terms on the right-hand side.

For $x\ge0$, we have $0\le h(x)-1\le\tfrac{x^2}3$. By this and \eqref{eq:unifdecay}, $|\mathcal G_\omega(s)|\le\tfrac{N-1}{3\omega}\,s\,|v_\omega'(s)|\le C\omega^{-1}se^{-s/2}$, and hence
\[
\|\mathcal G_\omega\|_{L^2(\RN)}\le C\omega^{-1}.
\]
For the nonlinear term, set $\nu:=\min\{1,p-2\}\in(0,1]$. The function $t\mapsto t^{p-1}$ is of class $C^{1,\nu}$ on bounded subsets of $[0,\infty)$, and $v_\omega$ and $Q$ are bounded. Hence $|\mathcal N_\omega|\le C\|\delta_\omega\|_{L^\infty(\RN)}^{\nu}|\delta_\omega|$, and
\[
\|\mathcal N_\omega\|_{L^2(\RN)}\le\varepsilon_\omega\|\delta_\omega\|_{L^2(\RN)},\qquad \varepsilon_\omega:=C\|\delta_\omega\|_{L^\infty(\RN)}^\nu\to0
\]
by Step~1.

Combining Lemma~\ref{lem:identQ}(d) with the above estimates, we obtain
\[
\|\delta_\omega\|_{H^2}\le C\|L_+\delta_\omega\|_{L^2}\le C\omega^{-1}+C\varepsilon_\omega\|\delta_\omega\|_{L^2}.
\]
Hence
\begin{equation}\label{eq:dbound}
\|\delta_\omega\|_{H^2(\RN)}\le C\omega^{-1}\qquad\text{for all sufficiently large }\omega .
\end{equation}

\medskip
\textbf{Step 3: proof of (i).} Let $w_\omega:=\omega \delta_\omega$. By \eqref{eq:dbound}, $(w_\omega)$ is bounded in $H^2_{\rm rad}(\RN)$, and $L_+w_\omega=\omega\mathcal G_\omega+\omega\mathcal N_\omega$. First, $\|\omega\mathcal N_\omega\|_{L^2}\le\varepsilon_\omega\|w_\omega\|_{L^2}\to0$. Second, for every $s>0$ we have $\omega\big(h(s/\sqrt\omega)-1\big)\to\tfrac{s^2}{3}$, since $h(x)=1+\tfrac{x^2}3+O(x^4)$, and $v_\omega'(s)\to Q'(s)$ by Lemma~\ref{lem:limit}. Hence $\omega\mathcal G_\omega(s)\to\tfrac{N-1}{3}sQ'(s)=f$ pointwise, and $|\omega\mathcal G_\omega|\le Cse^{-s/2} \in L^2(\RN)$. By dominated convergence, $\omega\mathcal G_\omega\to f$ in $L^2(\RN)$. Hence $L_+w_\omega\to f$ in $L^2_{\rm rad}(\RN)$, and $w_\omega\to L_+^{-1}f=Q_1$ in $H^2(\RN)$ by Lemma~\ref{lem:identQ}(d).

\medskip
\textbf{Step 4: two integrals against $Q_1$.} By Lemma~\ref{lem:identQ}(b) and the self-adjointness of $L_+$,
\begin{align*}
\int_{\RN}QQ_1 =-\frac12\int_{\RN} (L_+\Psi) Q_1 &=-\frac12\int_{\RN} \Psi f=-\frac{N-1}{6}\int_{\RN}\Big(\frac N2Q+y\cdot\nabla Q\Big)(y\cdot\nabla Q)dy\\
&=-\frac{N-1}{6}\Big(Y-\frac{N^2}{4}M_2\Big)=-\frac{N-1}{12}\,Z,
\end{align*}
where we used $\int Q\,y\cdot\nabla Q=-\tfrac N2M_2$, $(y\cdot\nabla Q)^2=|y|^2|\nabla Q|^2$ and Lemma~\ref{lem:identQ}(a). Similarly,
\[
\int_{\RN}Q^{p-1}Q_1 =-\frac1{p-2}\int_{\RN}(L_+Q) Q_1=-\frac1{p-2}\int_{\RN}Q f =\frac{(N-1)N}{6(p-2)} M_2=\frac{(N-1)N^2}{24}\,M_2 .
\]

\medskip
\textbf{Step 5: proof of (ii) for the mass.} By \eqref{eq:MPexact},
\[
M(-\omega)-M_2=\sigma_{N-1}\int_0^\infty(v_\omega^2-Q^2)\,s^{N-1}ds+\sigma_{N-1}\int_0^\infty v_\omega^2\,(V_\omega-1)\,s^{N-1}ds=:I_1+I_2 .
\]
We claim that
\begin{equation}\label{eq:I1I2}
\omega I_1\ \longrightarrow\ 2\int_{\RN}QQ_1\,dy,\qquad \omega I_2\ \longrightarrow\ \frac{N-1}{6}\,Z .
\end{equation}

\emph{The limit of $\omega I_1$.} Since $\omega(v_\omega^2-Q^2)=w_\omega(v_\omega+Q)$, we have $\omega I_1=\int_{\RN}w_\omega(v_\omega+Q)\,dy$. Here $w_\omega\to Q_1$ in $L^2(\RN)$ by Step~3, and $v_\omega+Q\to2Q$ in $L^2(\RN)$ by \eqref{eq:dbound}. Hence $w_\omega(v_\omega+Q)\to2QQ_1$ in $L^1(\RN)$.

\emph{The limit of $\omega I_2$.} Since $\frac{\sinh x}{x}=1+\frac{x^2}6+O(x^4)$ and $\sinh x\le x\cosh x\le xe^x$ for $x\ge0$, the volume factor satisfies
\begin{gather*}
0\le V_\omega(s)-1\le C\frac{s^2}{\omega} \text{ for }s\le\sqrt\omega, \qquad \omega\big(V_\omega(s)-1\big)\to\frac{N-1}{6}s^2,\\
V_\omega(s)\le e^{(N-1)s/\sqrt\omega}\ \text{ for all }s .
\end{gather*} 

We split $\omega I_2=I_2'+I_2''$, where $I_2'$ and $I_2''$ are the integrals over $\{s\le\omega^{1/4}\}$ and $\{s>\omega^{1/4}\}$, respectively. Since $\omega^{1/4}\le\sqrt\omega$ for $\omega\ge1$, the bounds on $V_\omega$ and \eqref{eq:unifdecay} give
\[
\mathbf 1_{\{s\le\omega^{1/4}\}}\,\omega\big(V_\omega(s)-1\big)v_\omega(s)^2s^{N-1}\le C\,s^{N+1}e^{-s},
\]
and the left-hand side converges to $\frac{N-1}{6}s^{2}Q(s)^2s^{N-1}$ for every $s>0$ by Lemma~\ref{lem:limit}. By dominated convergence, $I_2'\to\frac{N-1}{6}\,\sigma_{N-1}\int_0^\infty s^2Q^2s^{N-1}\,ds=\frac{N-1}{6}Z$. For $I_2''$, let $\omega$ be so large that $\frac{N-1}{\sqrt\omega}\le\frac12$. Then $V_\omega(s)\le e^{(N-1)s/\sqrt\omega}\le e^{s/2}$, and by \eqref{eq:unifdecay},
\[
0\le I_2''\le C\,\omega\int_{\omega^{1/4}}^\infty e^{-s/2}s^{N-1}\,ds\le C\,\omega\,e^{-\omega^{1/4}/4}\longrightarrow0.
\]
This proves \eqref{eq:I1I2}, and with Step~4, we obtain
\[
\omega\big(M(-\omega)-M_2\big)\ \longrightarrow\ 2\int QQ_1+\frac{N-1}{6}Z=-\frac{N-1}{6}Z+\frac{N-1}{6}Z=0 ,
\]
which is the first statement in (ii).

\medskip
\textbf{Step 6: proof of (ii) for the $L^p$-norm.} By \eqref{eq:MPexact},
\[
P(-\omega)-\omega\|Q\|_{L^p(\RN)}^p=\omega\,\sigma_{N-1}\int_0^\infty(v_\omega^p-Q^p)s^{N-1}ds+\omega\,\sigma_{N-1}\int_0^\infty v_\omega^p(V_\omega-1)s^{N-1}ds=:J_1+J_2 .
\]

\emph{The limit of $J_1$.} Since $v_\omega$ and $Q$ are bounded and $p>2$, Taylor's formula gives $|v_\omega^p-Q^p-pQ^{p-1}\delta_\omega|\le C\delta_\omega^2$. Moreover, $\omega\|\delta_\omega\|_{L^2}^2\le C\omega^{-1}$ by \eqref{eq:dbound}. Hence by Steps~3 and~4 and $p=\tfrac{2(N+2)}{N}$,
\[
J_1=p\int_{\RN}Q^{p-1}w_\omega\,dy+O(\omega^{-1})\ \longrightarrow\ p\int_{\RN}Q^{p-1}Q_1\,dy=\frac{(N-1)N(N+2)}{12}\,M_2 .
\]

\emph{The limit of $J_2$.} The argument for $\omega I_2$ applies verbatim with $v_\omega^2$ replaced by $v_\omega^p\le Ce^{-s}$. By Lemma~\ref{lem:identQ}(a), it gives
\[
J_2\ \longrightarrow\ \frac{N-1}{6}\int_{\RN}|y|^2Q^p\,dy=\frac{N-1}{6}\Big(\frac32Z+\Big(\frac{N^2}4-N\Big)M_2\Big).
\]
Adding the two limits, we obtain
\[
P(-\omega)-\omega\|Q\|_{L^p(\RN)}^p\ \longrightarrow\ \frac{N-1}{4}Z+\frac{(N-1)N^2}{8}\,M_2=P_1 .
\]

\medskip
\textbf{Step 7: proof of (iii).} By \eqref{eq:branchE} with $\lambda=-\omega$ and $\tfrac{p-2}{2p}=\tfrac1{N+2}$,
\[
\Et(U_{-\omega})=-\frac12\,\omega M(-\omega)-\frac12\La M(-\omega)+\frac{P(-\omega)}{N+2}.
\]
By (ii), $\omega M(-\omega)=\omega M_2+o(1)$, $M(-\omega)=M_2+o(1)$ and $P(-\omega)=\omega\|Q\|_{L^p(\RN)}^p+P_1+o(1)$. Hence
\[
\Et(U_{-\omega})=\omega\Big(\frac{\|Q\|_{L^p(\RN)}^p}{N+2}-\frac{M_2}{2}\Big)-\frac{\La M_2}{2}+\frac{P_1}{N+2}+o(1).
\]
The bracket vanishes, since $\|Q\|_{L^p(\RN)}^p=p\kappa$, $M_2=(p-2)\kappa=\tfrac4N\kappa$ and $\tfrac{p}{N+2}=\tfrac2N$ by Lemma~\ref{lem:Q}. Since $\La=\frac{(N-1)^2}{4}$, it follows that
\[
\Et(U_{-\omega})\ \longrightarrow\ \frac{P_1}{N+2}-\frac{(N-1)^2}{8}M_2=\frac{N-1}{8(N+2)}\big(2Z+N^2M_2-(N-1)(N+2)M_2\big)=\ell .
\]
Finally, $\ell\ge\tfrac{N-1}{8(N+2)}\big(NM_2-(N-2)M_2\big)=\tfrac{N-1}{4(N+2)}M_2$ by Lemma~\ref{lem:identQ}(c).
\end{proof}

Since $\ell>0$, there is $\underline\lambda<\La$ with $E(U_\lambda)>\tfrac12\La M(\lambda)$ for every $\lambda<\underline\lambda$. By Proposition~\ref{prop:upper}, such $U_\lambda$ is not a ground state of mass $M(\lambda)^{1/2}$. This proves Theorem~\ref{thm:A}(v).

By (ii), $\omega\big(M(-\omega)-\|Q\|_{L^2(\RN)}^2\big)\to0$. So whether $M$ approaches $\|Q\|_{L^2(\RN)}^2$ from above or from below as $\lambda\to-\infty$ is decided by the $o(\omega^{-1})$ terms, which we do not compute here. If it approaches from below, every mass slightly below $\|Q\|_{L^2(\RN)}$ is admissible.

\begin{remark}\label{rem:borderline}
Let $u_\varepsilon$ be the concentrating family defined before \eqref{eq:mass-exp}, with $a=\|Q\|_{L^2(\RN)}$. Then $E(u_\varepsilon)\to\frac12\La M_2+\ell$, so at the borderline mass this family also stays above $\frac12\La a^2$. Indeed, $\sinh^{N-1}r=r^{N-1}\big(1+\frac{N-1}6r^2+O(r^4)\big)$, and the computation leading to \eqref{eq:mass-exp}--\eqref{eq:p-exp} gives, with $Z_p:=\int_{\RN}|y|^2Q^p\,dy$,
\begin{align*}
\|w_\varepsilon\|_2^2&=M_2+\tfrac{N-1}6Z\varepsilon^2+o(\varepsilon^2),\\
\|\nabla_{\BN}w_\varepsilon\|_2^2&=\varepsilon^{-2}\|\nabla Q\|_{L^2(\RN)}^2+\tfrac{N-1}6Y+o(1),\\
\|w_\varepsilon\|_p^p&=\varepsilon^{-2}\|Q\|_{L^p(\RN)}^p+\tfrac{N-1}6Z_p+o(1).
\end{align*}
So $a^2/\|w_\varepsilon\|_2^2=1-\frac{N-1}{6}\frac{Z}{M_2}\varepsilon^2+o(\varepsilon^2)$. We insert this into $E(u_\varepsilon)$ and use $\|\nabla Q\|_{L^2(\RN)}^2=2\kappa$, $\|Q\|_{L^p(\RN)}^p=p\kappa$ and $M_2=\frac4N\kappa=(p-2)\kappa$ (Lemma~\ref{lem:Q}). The $\varepsilon^{-2}$-terms cancel, and Lemma~\ref{lem:identQ}(a) gives
\[
E(u_\varepsilon)\ \longrightarrow\ \frac{N-1}{12}\Big(Y+Z-\frac{N}{N+2}\,Z_p\Big)=\frac{N-1}{4(N+2)}\Big(Z+\frac{N^2}{2}M_2\Big)=\frac12\La M_2+\ell .
\]
\end{remark}

\section{An energy identity at the mass-critical exponent, and the case $N=3$}\label{sec:N3}

Throughout this section $p=\bar p$. We use the notation of Section~\ref{sec:conj} and the function $h(r)=r\coth r$ of Lemma~\ref{lem:rescale}, which satisfies $h>1$ on $(0,\infty)$. We first derive an energy identity along the branch in every dimension.

\subsection{An energy identity along the branch}

\begin{proposition}\label{prop:Eid}
Let $N\ge3$, $p=\bar p$ and $\lambda<\La$, and let $w:=\widehat{U_\lambda}$ be given by Lemma~\ref{lem:conjN}. Then, with $r=|y|$,
\begin{equation}\label{eq:pohN}
\|\nabla w\|_{L^2(\RN)}^2=\frac12\int_{\RN}rV_N'\,w^2\,dy+\frac1p\int_{\RN}\big(2\Upsilon_N-r\Upsilon_N'\big)\,w^p\,dy,
\end{equation}
and
\begin{equation}\label{eq:EtN}
\Et(U_\lambda)=\frac{N-1}{2(N+2)}\int_{\BN}(h-1)\,U_\lambda^{p}\dV-\frac{(N-1)(N-3)}{8}\int_{\BN}\frac{h-1}{\sinh^2r}\,U_\lambda^{2}\dV .
\end{equation}
\end{proposition}

\begin{proof}
Let $c_N:=\frac{N-1}{2}$. The map $y\mapsto\tanh\big(\frac{|y|}{2}\big)\frac{y}{|y|}$ is a diffeomorphism of $\RN$ onto $\BN$ that maps $\{|y|=r\}$ onto $\{d(x,0)=r\}$, and $r\mapsto\big(\frac{\sinh r}{r}\big)^{c_N}$ is even and analytic. Since $U_\lambda\in C^2(\BN)$ is radial, $w\in C^2(\RN)$. For radial functions, a direct computation gives
\[
\Delta_{\BN}\Big(\Big(\frac r{\sinh r}\Big)^{c_N}w\Big)=\Big(\frac r{\sinh r}\Big)^{c_N}\big(\Delta w-(V_N+\La)\,w\big),
\]
which is the conjugation of \cite[Section~4]{CM}. Hence the equation \eqref{eq:uncon} for $U_\lambda$ becomes
\begin{equation}\label{eq:wN}
-\Delta w+V_N\,w+(\La-\lambda)\,w=\Upsilon_N\,w^{p-1}\qquad\text{in }\RN .
\end{equation}
By \cite[Lemma~3.4]{MS}, whose assumption (3.2) holds because $U_\lambda\in H^1(\BN)$, we have $U_\lambda'/U_\lambda\to-\big(c_N+\sqrt{\La-\lambda}\big)$ as $r\to\infty$. Hence $w+|\nabla w|\le Ce^{-\sqrt{\La-\lambda}\,|y|/2}$.

We multiply \eqref{eq:wN} by $w$ and by $y\cdot\nabla w$, integrate over $\{|y|<R\}$ and let $R\to\infty$. The boundary terms tend to $0$, and since $V_N$ and $rV_N'$ are bounded, we obtain the Nehari and Pohozaev identities
\begin{align*}
\|\nabla w\|^2+\int V_N\,w^2+(\La-\lambda)\|w\|^2&=\int\Upsilon_N\,w^p,\\
\frac{N-2}{2}\|\nabla w\|^2+\frac12\int\big(NV_N+rV_N'\big)w^2+\frac N2(\La-\lambda)\|w\|^2&=\frac1p\int\big(N\Upsilon_N+r\Upsilon_N'\big)w^p,
\end{align*}
where all norms and integrals are on $\RN$. We multiply the first identity by $\frac N2$, subtract the second one, and use $\frac N2-\frac Np=\frac2p$, which holds because $N(p-2)=4$. This gives \eqref{eq:pohN}. By Lemma~\ref{lem:conjN} and \eqref{eq:pohN},
\[
\Et(U_\lambda)=\frac12\|\nabla w\|^2+\frac12\int V_N\,w^2-\frac1p\int\Upsilon_N\,w^p=\frac14\int\big(rV_N'+2V_N\big)w^2-\frac1{2p}\int r\Upsilon_N'\,w^p .
\]
Finally, $rV_N'+2V_N=-\frac{(N-1)(N-3)}{2}\,\frac{h-1}{\sinh^2r}$, $r\Upsilon_N'=-\frac{2(N-1)}{N}(h-1)\Upsilon_N$ and $\frac1{2p}=\frac{N}{4(N+2)}$, while $w^2r^{N-1}=U_\lambda^2\sinh^{N-1}r$ and $\Upsilon_Nw^pr^{N-1}=U_\lambda^p\sinh^{N-1}r$. This gives \eqref{eq:EtN}.
\end{proof}

By Proposition~\ref{thm:C}, Lemma~\ref{lem:minsol} and Theorem~\ref{thm:branch}(i), \eqref{eq:PGN} fails if and only if $\Et(U_\lambda)<0$ for some $\lambda$ with $M(\lambda)<\|Q\|_{L^2(\RN)}^2$. So \eqref{eq:PGN} holds if and only if the right-hand side of \eqref{eq:EtN} is nonnegative whenever $M(\lambda)<\|Q\|_{L^2(\RN)}^2$. By Theorem~\ref{thm:branch}(iv) and Proposition~\ref{prop:second}(iii), there are $\check\lambda,\hat\lambda<\La$ such that $\Et(U_\lambda)>0$ for $\lambda\le\check\lambda$ and $M(\lambda)\ge\|Q\|_{L^2(\RN)}^2$ for $\lambda\ge\hat\lambda$. So it suffices to check $\lambda$ in the bounded interval $(\check\lambda,\hat\lambda)$, which may be empty. For $N\ge4$, $V_N$ is increasing, so the first term in \eqref{eq:pohN} is positive and the second term in \eqref{eq:EtN} is negative, and the argument below does not apply. For $N=3$ both terms vanish.

\subsection{The case $N=3$}

From now on $N=3$, so that $\La=1$ and $\Upsilon_3(r)=\big(\frac r{\sinh r}\big)^{4/3}$. We write $\Upsilon:=\Upsilon_3$ and set
\[
\Upsilon_1(r):=\Upsilon(r)\,\frac{1+2h(r)}{3},\qquad r>0 .
\]

\begin{lemma}\label{lem:Ups}
$\Upsilon_1$ is strictly decreasing on $(0,\infty)$, and $\Upsilon_1<1$ there.
\end{lemma}

\begin{proof}
Since $\Upsilon(r)\to1$ and $h(r)\to1$ as $r\to0$, we have $\Upsilon_1(r)\to1$, so the second claim follows from the first. From $h=r\coth r$ we get $rh'=h-h^2+r^2$, and $r\Upsilon'=\frac43(1-h)\Upsilon$. Hence
\[
\frac{\Upsilon_1'}{\Upsilon_1}=\frac{4(1-h)}{3r}+\frac{2h'}{1+2h}=-\frac{2\big((7h+2)(h-1)-3r^2\big)}{3r(1+2h)} .
\]
Writing $\cosh^2r$, $\sinh^2r$ and $\sinh r\cosh r$ in terms of $t:=2r$ and expanding in powers of $t$, we obtain
\[
\sinh^2r\,\big((7h+2)(h-1)-3r^2\big)=\frac{t^2}{2}\cosh t+\frac54t^2-\frac54t\sinh t-\cosh t+1=\sum_{k\ge3}\frac{(4k+1)(k-2)}{2\,(2k)!}\,t^{2k},
\]
since the coefficients of $t^0$, $t^2$ and $t^4$ vanish. The right-hand side is positive for $t>0$, so $\Upsilon_1'<0$ on $(0,\infty)$.
\end{proof}

\begin{proof}[Proof of Theorem~\ref{thm:N3}]
For $N=3$ we have $a_1=\|Q\|_{L^2(\R^3)}$, so (i) is Theorem~\ref{thm:A}(i) and (iii).

\smallskip
To prove (ii), fix $\lambda<\La$ and let $w:=\widehat{U_\lambda}$. Since $V_3=0$, $p=\frac{10}{3}$ and $r\Upsilon'=\frac43(1-h)\Upsilon$, \eqref{eq:pohN} reads
\begin{equation}\label{eq:pohN3}
\|\nabla w\|_{L^2(\R^3)}^2=\frac35\int_{\R^3}\Upsilon_1\,w^p\,dy .
\end{equation}
On the other hand, $\|w\|_{L^2(\R^3)}^2=M(\lambda)$ by Lemma~\ref{lem:conjN}, and Weinstein's inequality on $\R^3$ reads $\frac35\|w\|_{L^p(\R^3)}^p\le\big(M(\lambda)/\|Q\|_{L^2(\R^3)}^2\big)^{2/3}\|\nabla w\|_{L^2(\R^3)}^2$. Since $w>0$ and $\Upsilon_1<1$ on $(0,\infty)$ by Lemma~\ref{lem:Ups}, \eqref{eq:pohN3} gives
\[
\|\nabla w\|_{L^2(\R^3)}^2<\frac35\|w\|_{L^p(\R^3)}^p\le\Big(\frac{M(\lambda)}{\|Q\|_{L^2(\R^3)}^2}\Big)^{2/3}\|\nabla w\|_{L^2(\R^3)}^2 ,
\]
and therefore $M(\lambda)>\|Q\|_{L^2(\R^3)}^2$.

By Theorem~\ref{thm:branch}(i), $\mathcal A_{\bar p}=\{M(\lambda)^{1/2}:\lambda<\La\}\subseteq(\|Q\|_{L^2(\R^3)},\infty)$, and the reverse inclusion is Theorem~\ref{thm:masses}(ii). The implication $\mu_k\to-\infty\Rightarrow a_k\to\|Q\|_{L^2(\R^3)}$ is also part of Theorem~\ref{thm:masses}(ii). Conversely, let $a_k\to\|Q\|_{L^2(\R^3)}$. By Theorem~\ref{thm:branch}(i), $M(\mu_k)=a_k^2\to\|Q\|_{L^2(\R^3)}^2$. A subsequence of $(\mu_k)$ converging to some $\bar\lambda<\La$ would give $M(\bar\lambda)=\|Q\|_{L^2(\R^3)}^2$ by Theorem~\ref{thm:branch}(iii), and a subsequence converging to $\La$ would give $M(\mu_k)\to\infty$ by Theorem~\ref{thm:branch}(iv). Both are impossible, so $\mu_k\to-\infty$.

\smallskip
For (iii), note that for $N=3$, \eqref{eq:EtN} is
\[
\Et(U_\lambda)=\frac15\int_{\mathbb B^3}(h-1)\,U_\lambda^p\dV ,
\]
which is positive because $h>1$ on $(0,\infty)$. This is (iii). By (i), $m(a)=\frac12\La a^2$ for every $a<\|Q\|_{L^2(\R^3)}$, so $a_c=\|Q\|_{L^2(\R^3)}$. Finally, for $N=3$ we have $\frac{N(N-1)}{6}=1=\La$, so \eqref{eq:PGNweak} is \eqref{eq:PGN} with strict inequality for every $u\neq0$.
\end{proof}

\section{The derivative of the mass map near $-\infty$}\label{sec:mono}

In this section, $N\ge3$ and $2<p<2^*$. We prove Theorem~\ref{thm:branch}(v) and the uniqueness statements in Theorem~\ref{thm:masses}(i) and (iii), and we write $H^1_{\mathrm{rad}}(\BN)^*$ for the dual of $H^1_{\mathrm{rad}}(\BN)$. 

\begin{lemma}\label{lem:C1}
The map $\lambda\mapsto U_\lambda$ is of class $C^1$ from $(-\infty,\La)$ into $H^1(\BN)$. Its derivative $\dot U_\lambda:=\partial_\lambda U_\lambda$ is radial, belongs to $C^2(\BN)$, and solves
\begin{equation}\label{eq:Zeq}
-\Delta_{\BN}\dot U_\lambda-\lambda\dot U_\lambda-(p-1)U_\lambda^{p-2}\dot U_\lambda=U_\lambda\qquad\text{in }\BN .
\end{equation}
In particular, $M\in C^1((-\infty,\La))$ and $M'(\lambda)=2\int_{\BN}U_\lambda\dot U_\lambda\dV$.
\end{lemma}

\begin{proof}
We apply the implicit function theorem in $H^1_{\mathrm{rad}}(\BN)$. For $u\in H^1_{\mathrm{rad}}(\BN)$ and $\lambda<\La$, let $F(u,\lambda)\in H^1_{\mathrm{rad}}(\BN)^*$ be given by
\[
\langle F(u,\lambda),\varphi\rangle=\int_{\BN}\big(\nabla_{\BN}u\cdot\nabla_{\BN}\varphi-\lambda u\varphi-|u|^{p-2}u\varphi\big)\dV .
\]
Then $F$ is of class $C^1$ and $F(U_\lambda,\lambda)=0$. Since $u$ is radial, replacing a test function by its average over the rotations about $0$ does not change this integral. So $F(u,\lambda)=0$ means that $u$ is a weak solution in $H^1(\BN)$ of $-\Delta_{\BN}u=\lambda u+|u|^{p-2}u$, and the same remark applies to the linearized equation below.

\smallskip
Fix $\bar\lambda<\La$ and set $U:=U_{\bar\lambda}$. The derivative $\mathcal L:=D_uF(U,\bar\lambda)$ is given by
\[
\langle\mathcal L\varphi,\psi\rangle=\int_{\BN}\big(\nabla_{\BN}\varphi\cdot\nabla_{\BN}\psi-\bar\lambda\varphi\psi-(p-1)U^{p-2}\varphi\psi\big)\dV .
\]
By Lemma~\ref{lem:equiv}, the first two terms define an isomorphism of $H^1_{\mathrm{rad}}(\BN)$ onto its dual, and since $U(x)\to0$ as $d(x,0)\to\infty$, the last term is a compact perturbation. Hence $\mathcal L$ is a Fredholm operator of index $0$, and and it is an isomorphism as soon as it is injective.

\smallskip
Injectivity is the radial nondegeneracy of $U$. If $\mathcal L\varphi=0$, then $\varphi$ solves $-\Delta_{\BN}\varphi-\bar\lambda\varphi=(p-1)U^{p-2}\varphi$ in $\BN$. By \cite[Theorem~1.1]{GaS}, the solutions of this equation in $H^1(\BN)$ are the linear combinations of the derivatives of $U$ along the hyperbolic translations. Each of these derivatives is odd in $x$, so the only radial function among these combinations is $0$, and $\varphi=0$ (see also \cite[Theorem~3.1]{GaS}).

\smallskip
By the implicit function theorem, there are $\delta>0$ and a $C^1$ map $\lambda\mapsto u(\lambda)$ from $(\bar\lambda-\delta,\bar\lambda+\delta)$ into $H^1_{\mathrm{rad}}(\BN)$ with $u(\bar\lambda)=U$ and $F(u(\lambda),\lambda)=0$. It remains to show that $u(\lambda)=U_\lambda$. Testing $F(u(\lambda),\lambda)=0$ with the negative part $u(\lambda)^-$ gives $\normlam{u(\lambda)^-}{\lambda}^2=\|u(\lambda)^-\|_p^p$, so by \eqref{eq:Slam} and \eqref{eq:Slower}, either $u(\lambda)^-=0$ or $\|u(\lambda)^-\|_p^{p-2}\ge S_\La$. Since $\|u(\lambda)^-\|_p\le\|u(\lambda)-U\|_p\to0$ as $\lambda\to\bar\lambda$, we get $u(\lambda)\ge0$, and $u(\lambda)\neq0$, for $\lambda$ close to $\bar\lambda$. Then $u(\lambda)$ is a positive solution of \eqref{eq:uncon}, as in the proof of Lemma~\ref{lem:Sattained}, and $u(\lambda)=U_\lambda\circ T$ for an isometry $T$ by Theorem~\ref{thm:MS}(b) and (c). Since $u(\lambda)$ is radial and $U_\lambda\circ T$ has its only maximum point at $T^{-1}(0)$, the isometry $T$ fixes $0$, and $u(\lambda)=U_\lambda$.

\smallskip
Thus $\lambda\mapsto U_\lambda$ is of class $C^1$. Differentiating $F(U_\lambda,\lambda)=0$ with respect to $\lambda$ shows that $\dot U_\lambda$ is a weak solution of \eqref{eq:Zeq}, and elliptic regularity gives $\dot U_\lambda\in C^2(\BN)$. Finally, $M'(\lambda)=2\int_{\BN}U_\lambda\dot U_\lambda\dV$.
\end{proof}

We use the notation $\alpha=\frac1{p-2}$, $\lambda=-\omega$, $v_\omega$ and $V_\omega$ of Section~\ref{sec:D}. As in Section~\ref{sec:second}, $L_+:=-\Delta+1-(p-1)Q^{p-2}$, and radial functions on $\RN$ are identified with their profiles. Two facts from Section~\ref{sec:second} hold for every $p\in(2,2^*)$, with the same proofs. First, Step~1 of the proof of Proposition~\ref{prop:second} does not use $p=\bar p$, so \eqref{eq:unifdecay} holds, $\|v_\omega\|_{H^2(\RN)}\le C$ and $\|v_\omega-Q\|_{L^\infty(\RN)}\to0$. Second, the kernel of $L_+$ is spanned by $\partial_1Q,\dots,\partial_NQ$ for every $p\in(2,2^*)$ \cite[Lemma~2.1]{CGNT}, so the proof of Lemma~\ref{lem:identQ}(d) shows that $L_+$ is an isomorphism of $H^2_{\rm rad}(\RN)$ onto $L^2_{\rm rad}(\RN)$. We denote by $\|L_+^{-1}\|$ the norm of its inverse from $L^2_{\rm rad}(\RN)$ to $H^2_{\rm rad}(\RN)$.

\begin{proof}[Proof of Theorem~\ref{thm:branch}(v)]
By Lemma~\ref{lem:C1} and Proposition~\ref{prop:action}, $M$ and $P$ are of class $C^1$, and $P'=-\frac{p}{p-2}M$. Let $\gamma:=2\alpha-\frac N2$, and for $\omega>0$ let
\[
\zeta_\omega(s):=\omega^{1-\alpha}\dot U_{-\omega}\big(s/\sqrt\omega\big),\qquad s\ge0 .
\]
If we insert $U_{-\omega}(r)=\omega^{\alpha}v_\omega(\sqrt\omega\,r)$ and $\dot U_{-\omega}(r)=\omega^{\alpha-1}\zeta_\omega(\sqrt\omega\,r)$ into the radial form of \eqref{eq:Zeq}, every term carries the factor $\omega^\alpha$, since $\alpha(p-2)=1$. As in the proof of Lemma~\ref{lem:rescale}, we obtain
\begin{equation}\label{eq:zetaeq}
-\zeta_\omega''-\frac{N-1}{s}\,h\Big(\frac s{\sqrt\omega}\Big)\zeta_\omega'+\zeta_\omega-(p-1)v_\omega^{p-2}\zeta_\omega=v_\omega\qquad\text{for }s>0 .
\end{equation}
Moreover, the substitution $r=s/\sqrt\omega$ in $M'(-\omega)=2\sigma_{N-1}\int_0^\infty U_{-\omega}\dot U_{-\omega}\sinh^{N-1}r\,dr$ gives
\begin{equation}\label{eq:Mprime}
M'(-\omega)=2\,\omega^{\gamma-1}\int_{\RN}v_\omega\,\zeta_\omega\,V_\omega\,dy.
\end{equation}

We next show that $\zeta_\omega$ is bounded in $H^2_{\rm rad}(\RN)$ for large $\omega$. Since $V_\omega\ge1$, the same substitution gives $\|\zeta_\omega\|_{H^1(\RN)}^2\le C(\omega)\|\dot U_{-\omega}\|_{H^1}^2$, so $\zeta_\omega\in H^1(\RN)$. Let $b_\omega(s):=\frac{N-1}{s}\big(h(s/\sqrt\omega)-1\big)$. Since $1\le h(x)\le1+x$ for $x\ge0$, we have $0\le b_\omega\le\frac{N-1}{\sqrt\omega}$, and \eqref{eq:zetaeq} reads
\[
-\Delta\zeta_\omega+\zeta_\omega=v_\omega+(p-1)v_\omega^{p-2}\zeta_\omega+b_\omega\zeta_\omega'\qquad\text{in }\RN\setminus\{0\}.
\]
The right-hand side belongs to $L^2(\RN)$, and since $\zeta_\omega\in H^1(\RN)$ and $N\ge3$, the equation holds in the sense of distributions on $\RN$. Hence $\zeta_\omega\in H^2_{\rm rad}(\RN)$ and $L_+\zeta_\omega=v_\omega+\mathcal R_\omega\zeta_\omega$, where
\[
\mathcal R_\omega\zeta:=b_\omega\zeta'+(p-1)\big(v_\omega^{p-2}-Q^{p-2}\big)\zeta,\qquad \|\mathcal R_\omega\zeta\|_{L^2(\RN)}\le\varepsilon_\omega\|\zeta\|_{H^2(\RN)},
\]
with $\varepsilon_\omega:=\frac{N-1}{\sqrt\omega}+(p-1)\|v_\omega^{p-2}-Q^{p-2}\|_{L^\infty(\RN)}$. Since $t\mapsto t^{p-2}$ is H\"older continuous on bounded subsets of $[0,\infty)$ and $\|v_\omega-Q\|_{L^\infty(\RN)}\to0$, we have $\varepsilon_\omega\to0$. Therefore $\|\zeta_\omega\|_{H^2}\le \|L_+^{-1}\|\big(\|v_\omega\|_{L^2}+\varepsilon_\omega\|\zeta_\omega\|_{H^2}\big)$, and $\|\zeta_\omega\|_{H^2(\RN)}\le2\|L_+^{-1}\|\|v_\omega\|_{L^2(\RN)}\le C$ when $\|L_+^{-1}\|\varepsilon_\omega\le\frac12$.

\smallskip
To identify the limit of $\zeta_\omega$, let $\Phi:=\alpha Q+\frac12\,y\cdot\nabla Q\in H^2_{\rm rad}(\RN)$. For $\tau>0$, the function $Q_\tau(y):=\tau^{\alpha}Q(\sqrt\tau\,y)$ solves $-\Delta Q_\tau+\tau Q_\tau=Q_\tau^{p-1}$, and $\frac{d}{d\tau}Q_\tau\big|_{\tau=1}=\Phi$, so differentiating at $\tau=1$ gives $L_+\Phi=-Q$. Hence $L_+(\zeta_\omega+\Phi)=(v_\omega-Q)+\mathcal R_\omega\zeta_\omega$, and the bound above gives
\[
\|\zeta_\omega+\Phi\|_{H^2(\RN)}\le \|L_+^{-1}\|\big(\|v_\omega-Q\|_{L^2(\RN)}+C\varepsilon_\omega\big)\longrightarrow0 ,
\]
since $v_\omega\to Q$ in $L^2(\RN)$ by Lemma~\ref{lem:limit}, \eqref{eq:unifdecay} and dominated convergence.

Finally, since $\frac{\sinh x}{x}\le e^x$, \eqref{eq:unifdecay} gives $0\le v_\omega V_\omega\le Ce^{-s/2}e^{(N-1)s/\sqrt\omega}\le Ce^{-s/4}$ for $\omega\ge\omega_0$, so $v_\omega V_\omega\to Q$ in $L^2(\RN)$ by dominated convergence. Using $\int_{\RN}Q\,y\cdot\nabla Q\,dy=-\frac N2\|Q\|_{L^2(\RN)}^2$, we obtain
\[
\int_{\RN}v_\omega\,\zeta_\omega\,V_\omega\,dy\ \longrightarrow\ -\int_{\RN}Q\,\Phi\,dy=-\Big(\alpha-\frac N4\Big)\|Q\|_{L^2(\RN)}^2=-\frac\gamma2\,\|Q\|_{L^2(\RN)}^2 ,
\]
and \eqref{eq:Mprime} gives $M'(-\omega)=\omega^{\gamma-1}\big(-\gamma\|Q\|_{L^2(\RN)}^2+o(1)\big)$, which is the asserted formula. If $p\neq\bar p$, then $\gamma\neq0$, and there is $\lambda_*<\La$ such that $M'$ has the sign of $-\gamma$ on $(-\infty,\lambda_*]$, that is, $M'<0$ there if $p<\bar p$ and $M'>0$ if $p>\bar p$.

It remains to prove the uniqueness statements of Theorem~\ref{thm:masses}. Let $p>\bar p$. Since $M$ is continuous and positive on $[\lambda_*,\La)$ and $M(\lambda)\to\infty$ as $\lambda\to\La^-$, we have $\underline a^2:=\inf_{[\lambda_*,\La)}M>0$. For $0<a<\underline a$, the set $M^{-1}(a^2)$ is contained in $(-\infty,\lambda_*)$, where $M$ is strictly increasing, and it is nonempty by Theorem~\ref{thm:masses}(iii). So it consists of one point, and the claim follows from Theorem~\ref{thm:branch}(i). If $p<\bar p$, then $M$ is strictly decreasing on $(-\infty,\lambda_*]$ and $M(\lambda)\to+\infty$ as $\lambda\to-\infty$, so $M$ maps $(-\infty,\lambda_*]$ bijectively onto $[M(\lambda_*),\infty)$, and we conclude again with Theorem~\ref{thm:branch}(i).
\end{proof}
\section*{Declarations}

\smallskip
\noindent\textbf{Funding.} 
The first author gratefully acknowledges the financial support provided by the Anusandhan National Research Foundation (ANRF), India, under the project sanction number ANRF/ARGM/2025/002376/MTR. D. Gupta gratefully acknowledges the support of the postdoctoral fellowship DGAPA, UNAM.

\smallskip
\noindent\textbf{Conflict of interest.} The authors declare that they have no conflict of interest.

\smallskip
\noindent\textbf{Data availability.} Data sharing is not applicable to this article, as no datasets were generated or analyzed during the current study.

\begingroup
\fontsize{11pt}{12.5pt}\selectfont
\bibliographystyle{siam}
\bibliography{ref}
\endgroup
\end{document}